\documentclass[11pt]{amsart}

\usepackage{amsfonts,latexsym,rawfonts,amsmath,amssymb,amsthm}
\usepackage[plainpages=false]{hyperref}

\usepackage{mathrsfs}
\usepackage{enumerate}

\usepackage{ragged2e}

\usepackage{graphicx}
\usepackage{tikz}

\allowdisplaybreaks[4]

\RequirePackage{color}

\definecolor{ink}{HTML}{173750}
\definecolor{sea}{HTML}{006665}

\numberwithin{equation}{section}

\theoremstyle{plain}

\newtheorem{lemma}{Lemma}[section]
\newtheorem{proposition}{Proposition}[section]

\newtheorem{theorem}{Theorem}[section]

\newcommand{\beq}{\begin{equation}}
\newcommand{\eeq}{\end{equation}}
\newcommand{\beqs}{\begin{eqnarray*}}
\newcommand{\eeqs}{\end{eqnarray*}}
\newcommand{\beqn}{\begin{eqnarray}}
\newcommand{\eeqn}{\end{eqnarray}}
\newcommand{\beqa}{\begin{array}}
\newcommand{\eeqa}{\end{array}}

\def\pom{\partial\Omega}

\def\eps{\varepsilon}

\newcommand{\R}{\mathbb R}
\newcommand{\dd}{\,\mathrm d}
\newcommand{\HH}{\mathcal H}
\newcommand{\nn}[1]{\lVert #1\rVert_\lambda}
\newcommand{\ip}[2]{\langle #1,#2\rangle_\lambda}
\newcommand{\Id}{\mathrm{Id}}
\newcommand{\dist}{\operatorname{dist}}

\begin{document}

\title[The critical Neumann problem]
{{Infinitely many positive solutions to the \\
critical Neumann problem by minimax principle}}

\author{Xu-Jia Wang \& Xinyue Zhang}
\address{Xu-Jia Wang,
Institute for Theoretical Sciences, Westlake University, Hangzhou, 310030, China.}
\email{wangxujia@westlake.edu.cn}

\address{Xinyue Zhang,
Institute for Theoretical Sciences, Westlake University, Hangzhou, 310030, China.}
\email{zhangxinyue@westlake.edu.cn}



\begin{abstract}
We adapt the minimax-flow-degree method in \cite{WZ}
to study the critical Neumann problem for the equation 
$-\Delta u+\lambda u=u^{(n+2)/(n-2)}$
 on a smooth bounded domain.
For any given constant $\lambda>0$, we obtain infinitely many nonconstant
positive solutions with pairwise distinct energies if $n\ge4$.
The same conclusion holds for $n=3$ if the mean curvature is negative
at some boundary point.
\end{abstract}

\maketitle

\baselineskip13.8pt
\parskip4pt

\section{Introduction}\label{intro}

Let $\Omega\subset\R^n$ be a smooth bounded connected domain,
$n\ge3$. Denote by $\nu$ the unit outward normal to $\partial\Omega$.
In this paper we study the Neumann problem
\begin{equation}\label{np}
 \begin{cases}
 -\Delta u+\lambda u=u^{p-1} & \text{in }\Omega,\\
 \partial_\nu u=0            & \text{on }\partial\Omega,\\
 u>0                         & \text{on }\overline\Omega,
 \end{cases}
\end{equation}
where $p=2^*=\frac{2n}{n-2}$ is the critical Sobolev exponent,
$\lambda>0$ is any given constant.
Denote by $H$ the mean curvature of $\pom$.
Our main result is the following.

\begin{theorem}\label{main}
Let $\Omega\subset\R^n$ be a bounded domain with smooth boundary.
Assume $n\ge 4$, or $n=3$ and $\min_{\partial\Omega}H<0$.
Then for every $\lambda>0$, problem \eqref{np} admits infinitely many
nonconstant solutions.
\end{theorem}

The Neumann problem \eqref{np} has been extensively studied.
If $2<p<\frac {2n}{n-2}$,
Lin, Ni and Takagi \cite{LNT} proved that every positive solution is constant when $\lambda$ is small.
In the critical case $p=\frac {2n}{n-2}$,
a well-known conjecture by Lin and Ni \cite{LN}
asks whether the same conclusion holds for sufficiently small $\lambda>0$.
On the other hand, a conjecture of Wang, Wei and Yan \cite{WWY10, WWY11}
asks whether problem \eqref{np} admits infinitely many solutions
if $\min_{\partial\Omega}H<0$.
Theorem \ref{main} confirms the conjecture in \cite{WWY10, WWY11} for all dimensions
and shows that the Lin-Ni conjecture is false for all dimensions $n\ge 4$,
and for $n=3$ if $\min_{\partial\Omega}H<0$.

There are very rich results on the existence and multiplicity of solutions to the Neumann problem \eqref{np}.
When $2<p<\frac {2n}{n-2}$, it was proved by the Lyapunov-Schmidt reduction
that for any $k, l\ge 0$ ($k+l\ge 1$),
\eqref{np} admits a multi-peak solution with $k$-interior peaks and $l$-boundary peaks,
provided $\lambda$ is sufficiently large \cite{DY, GW99, GW00}.
This result was extended to the $p$-Laplace equation in \cite{WZ} by a new minimax principle,
without any additional conditions on the boundary.

In the critical growth case, for large constant $\lambda>0$,
the existence of a nonconstant least-energy solution to \eqref{np} was obtained by the first author \cite{W91}.
The least-energy solution has a unique maximum point $x_\lambda \in\partial\Omega$ and
$H(x_\lambda)\rightarrow\max_{\partial\Omega}H$ as $\lambda\to\infty$ \cite{APY}.
See \cite{AM,AMY} for further discussions on the role of the boundary geometry and topology.
Wei and Yan \cite{WY07} constructed solutions with
$k$ boundary peaks near a strict positive local minimum of $H$.

For small $\lambda>0$,
Zhu \cite{Zhu} proved uniqueness on convex
domains in $\R^3$ for small $\lambda$.
See also Wei and Xu \cite{WX}.
On a general smooth bounded domain in $\R^3$,
very recently Yang and Zhang \cite{YZ3} proved that
for all sufficiently small $\lambda>0$,
\eqref{np} has a nonconstant solution if and only if
$\min_{\partial\Omega}H<0$.

The situation changes in dimensions four, five and six.
Adimurthi and Yadava \cite{AY} found nonconstant radial
solutions on balls in these dimensions. On general domains in
dimension five, Rey and Wei \cite{RW} constructed solutions with
$k$ interior peaks for $k\ge1$ and $0<\lambda<\lambda_k(\Omega)$.
In dimensions four and six,
Wei, Xu and Yang \cite{WXY} constructed solutions with one interior
peak as $\lambda\downarrow0$.
On the other hand, if $n=3$ or $n\ge7$, and $H>0$ on $\partial\Omega$,
Druet, Robert and Wei \cite{DRW} proved that for each $\Lambda>0$ there is
a $\lambda_{\Omega,\Lambda}>0$ such that
when $0<\lambda<\lambda_{\Omega, \Lambda}$,
a solution of \eqref{np} satisfying $ \int_\Omega u^p\le\Lambda$ is a constant.

Wang, Wei and Yan \cite{WWY10, WWY11} obtained infinitely many solutions
on domains with suitable rotation and reflection symmetries.
For $n\ge7$, very recently Yang and Zhang \cite{YZhigh} proved the existence of infinitely many
solutions for general bounded and smooth domains by the method of Lyapunov-Schmidt reduction.
In this paper we adopt the minimax principle in \cite{WZ} to prove Theorem \ref{main}
for all dimensions $n\ge 3$.

\subsection{Framework of the proof}\label{intro:framework}

Theorem \ref{main} is proved by a minimax-flow-degree argument adapted from \cite{WZ}.
Given the integer $k=2^j$, as in \cite{WZ}  we start a negative gradient
flow from a family of functions with $k$ peaks. Among all these
trajectories we choose by degree theory one whose limiting energy is the largest.
Along this trajectory we find a sequence that converges weakly to
a nonzero solution $u_k$. Letting $k$ tend to infinity,
we distinguish the solutions by their energies. 

On $\HH=H^1(\Omega)$ we use the inner product and norm
\[
 \ip{u}{v}=\int_\Omega(\nabla u\cdot\nabla v+\lambda uv),
 \qquad \nn u^2=\ip{u}{u}.
\]
For $u_+=\max\{u,0\}$, set
\begin{equation}\label{Funct}
 J(u)=\frac12\nn u^2-\frac1p\int_\Omega u_+^p .
\end{equation}
Every nonzero critical point of $J$ is a positive solution of \eqref{np}.  

Let $\mathcal A_k$ be a compact family of sums of $k$ projected bubbles (see \eqref{P-bubble}). 
In each sum the bubbles have a common scale. Their centers
and amplitudes can vary. Denote by $\varphi_t(v)$ the solution at
time $t$ to the flow
\begin{equation}\label{intro:flow}
 \dot u=\frac {-\chi(J(u))} {1+\nn{\nabla J(u)}} \nabla J(u),
 \qquad u(0)=v,
\end{equation}
where 
$\dot u =\partial_t u$, 
$$\nabla J(u)=-\Delta u+\lambda u-u_+^{p-1}, $$
the cutoff $0\le\chi\le1$,  and $\chi=1$ at the levels used to obtain a solution.
This flow gives the deformation in the minimax argument.

At time $t$ take the largest energy in the deformed family.
Since each trajectory has nonincreasing energy, so does this maximum.
We set
\begin{equation}\label{intro:minimax}
 \begin{split}
 M(t) &=\max_{v\in\mathcal A_k}J(\varphi_t(v)),\\
 c_k & =\lim_{t\to\infty}M(t)=\inf_{t\ge0}M(t).
 \end{split}
\end{equation}
Let $E_0$ be the limiting energy of one projected bubble of unit amplitude.
In Section~\ref{ex:conclusion} we  prove
\begin{equation}\label{goal}
 kE_0<c_k\le M(0)\le kE_0+\eta_k\ \ \text{with}\ \ 
 \eta_k\longrightarrow0\quad\text{as }k\to\infty .
\end{equation}

The maximizer in \eqref{intro:minimax} may change with $t$.
For each integer $\ell\ge1$ consider the set
\[
 \{v\in\mathcal A_k:J(\varphi_\ell(v))\ge c_k\}.
\]
It is closed and nonempty since $M(\ell)\ge c_k$. As $\ell$ increases
these sets decrease. Compactness gives a common point $v_k$.
For $u(t)=\varphi_t(v_k)$ we then have
\[
       c_k\le J(u(t))\le M(t)\longrightarrow c_k .
\]
This proves the minimax identity
\begin{equation}\label{intro:identity}
 \max_{v\in\mathcal A_k}\inf_{t\ge0}J(\varphi_t(v))
 =c_k=
 \inf_{t\ge0}\max_{v\in\mathcal A_k}J(\varphi_t(v)).
\end{equation}

Along this trajectory $\chi=1$. By \eqref{intro:flow},
\[
 \int_\ell^{\ell+1}
 \frac{\nn{\nabla J(u(t))}^2}{1+\nn{\nabla J(u(t))}}\,\dd t
 = J(u(\ell))-J(u(\ell+1))\longrightarrow0 .
\]
Thus for some $t_\ell\in[\ell,\ell+1]$ we have
\begin{equation}\label{intro:ps}
 J(u(t_\ell))\longrightarrow c_k,\qquad
 \|J'(u(t_\ell))\|_{\HH'}\longrightarrow0 .
\end{equation}
By Lemma~\ref{ex:gap}, this Palais--Smale sequence has a subsequence with
\[
 u(t_\ell)\rightharpoonup u_k\quad\text{in }\HH,\qquad J'(u_k)=0 .
\]
To complete the proof, we need to show that $u_k\ne0$ and that
infinitely many of the solutions $u_k$ have distinct energies.

\subsection{Energy bounds and weak limits}\label{intro:bounds}

We encounter two difficulties with the above framework.
The first one is to establish the energy bounds in \eqref{goal}, 
for which we need to show $\inf_{t\ge0} M(t)>kE_0$ for each fixed $k$,
even though the bubbles on a fiber may have different scales.
The second one is the loss of compactness at the critical
exponent. Due to concentration, we may have $J(u_k)<c_k$.
We therefore need to distinguish the solutions $u_k$ without
knowing how much energy is lost in taking the weak limit.

For the standard bubble and its rescalings we write
\begin{equation}\label{bubble}
 U(y)=\frac{[n(n-2)]^{(n-2)/4}}{(1+|y|^2)^{(n-2)/2}},\qquad
 U_{s,x}(y)=s^{-(n-2)/2}U\left(\frac{y-x}{s}\right).
\end{equation}
The {\it projected bubble} $P_{s,x}$ solves
\begin{equation}\label{P-bubble}
\begin{split}
 -\Delta P_{s,x}+\lambda P_{s,x} & =U_{s,x}^{p-1}\quad\text{in }\Omega,\\
 \qquad \partial_\nu P_{s,x} & =0\quad\text{on }\partial\Omega .
 \end{split}
\end{equation}
Put
\[
 S=\int_{\R^n}|\nabla U|^2=\int_{\R^n}U^p,\qquad e=\frac{S}{2n}.
\]
A bubble at the boundary carries energy $e$ in the limit. An interior
bubble carries $2e$. We use boundary centers in dimension three and
interior centers in higher dimensions. Thus
\[
 E_0=e\quad(n=3),\qquad E_0=2e\quad(n\ge4).
\]

To bound $M(0)$ from above we use trial functions of the form
\[
       v=\sum_{i=1}^k (1+b_i)P_{s,x_i}
\]
We take the common scale $s$ small compared with the distances
between centers. In the upper bound \eqref{ex:upper}, both the changes in
amplitude and the interactions between bubbles contribute negative
terms. We choose the largest allowed scale so that the sum of the
one-bubble errors is at most $\eta_k$. This gives
$M(t)\le M(0)\le kE_0+\eta_k$.

For the lower bound we construct families $F\subset\HH$, called
fibers, such that
\[
 \inf_{v\in F}J(v)>kE_0,\qquad
\varphi_t(\mathcal A_k)\cap F\ne\varnothing\quad(t\ge0).
\]
Thus for each $t\ge0$, some initial function $v_t\in\mathcal A_k$
satisfies $\varphi_t(v_t)\in F$. This gives the uniform lower bound
\[
       M(t)\ge J(\varphi_t(v_t))\ge\inf_F J>kE_0 .
\]

Each fiber consists of functions of the form
\[
       \sum_{i=1}^k P_{\delta_i,y_i}+w .
\]
Here $w$ is small and orthogonal to the projected bubbles and their
derivatives with respect to scale and center. The amplitudes are one,
and the scales vary subject to
\[
 \sum_i\delta_i=d_0\quad(n=3),\qquad
 \sum_i\delta_i^2=d_0\quad(n\ge4),
\]
where $d_0>0$ is small and fixed on each fiber. For fixed $k$ the
centers stay apart. They lie on a boundary patch where $H<0$ for
$n=3$ and in a fixed interior ball for $n\ge4$. By \eqref{ex:J3} and \eqref{ex:J4}, the
leading energy correction for each bubble is a positive multiple of
\[
 \begin{cases}
 -H(y_i)\delta_i\log(1/\delta_i),&n=3,\\[3pt]
 \lambda\delta_i^2\log(1/\delta_i),&n=4,\\[3pt]
 \lambda\delta_i^2,&n\ge5 .
 \end{cases}
\]

For fixed $k$ and small $d_0$, the sum of these corrections dominates
the interactions. The constraint keeps the largest scale bounded away
from zero on each fiber. In Section~\ref{ex:fiber} we control $w$ by
bounding the second variation from below on the orthogonal space,
uniformly in $k$. This yields $\inf_F J>kE_0$.

We choose the centers so that $\mathcal A_k$ meets each fiber
transversely at a single point. For $n=3,4$, the fiber centers are
fixed and the initial centers vary freely. For $n\ge5$, the initial
centers lie on a line. We start with one point and split each point
into two at each step. After $j$ steps we have $k=2^j$ fiber centers.

The cutoff in \eqref{intro:flow} fixes the functions corresponding to
the boundary of the initial parameter set. At the prescribed radius
$\nn w=r$, the energy exceeds $M(0)$, so no descending trajectory
from $\mathcal A_k$ can reach such a point. By Proposition~\ref{tree:degree},
the intersection persists for all $t$. Taking the supremum over the
chosen fibers gives
\begin{equation}\label{wz}
 kE_0<\sup_F\inf_{v\in F}J(v)
       \le\inf_{t\ge0}M(t)=c_k\le M(0)\le kE_0+\eta_k .
\end{equation}

By Section~\ref{ex:ps}, the energy lost in the weak limit is a sum of
bubble energies, each equal to $e$ or $2e$. Thus for some integer $m_k\ge0$,
\[
 J(u_k)=c_k-m_ke
       =\left(\frac{kE_0}{e}-m_k\right)e+(c_k-kE_0).
\]
The coefficient of $e$ is an integer. Since $0<c_k-kE_0\le\eta_k<e$
for large $k$, the remainder modulo $e$ satisfies
\begin{equation}\label{ex:residue}
 0<J(u_k)-e\left\lfloor\frac{J(u_k)}e\right\rfloor
   =c_k-kE_0\le\eta_k .
\end{equation}
In particular $u_k\ne0$. As $k\to\infty$ through powers of two,
these positive remainders tend to zero. A finite set of energies
cannot have this property, so infinitely many solutions have distinct
energies. At most one is constant.

This paper is arranged as follows.
In Section~\ref{tree}, we construct the two families of functions and proves
that their intersection persists under suitable deformations.
In Section~\ref{ex:init} and Section~\ref{ex:fiber}, 
we establish upper and lower bounds for the functional $J$.
In Section~\ref{ex:ps} we compute the energy lost along a Palais--Smale
sequence. In Section~\ref{ex:conclusion} we choose the parameters,
apply the intersection result to the flow, and obtain \eqref{wz}.
We then select one trajectory, pass to a weak limit and use
\eqref{ex:residue} to finish the proof of Theorem~\ref{main}.

\vskip20pt


\section{Intersection preserved by deformation}\label{tree}

We construct two transverse families of bubble centers, show in
Proposition~\ref{tree:degree} that their intersection persists under
deformations, and verify nondegeneracy and uniqueness in Lemmas~\ref{tree:gram}
and~\ref{tree:match}.

Let $k=2^j$, $j\ge 1$. Set $M=\partial\Omega$ if $n=3$ and $M=\Omega$ if
$n\ge 4$, with $m=\dim M$, and let $\mathcal M$ be the space of unordered
$k$-tuples of distinct points in $M$, with $mk$-dimensional charts from
disjoint coordinate neighborhoods. We construct smooth submanifolds
$X,K\subset\mathcal M$, for the initial and fiber centers, with $K$ compact
without boundary and
\begin{equation}\label{tree:transverse}
 \begin{aligned}
  X\cap K&=\{x^0\},\\
  T_{x^0}X\oplus T_{x^0}K&=T_{x^0}\mathcal M.
 \end{aligned}
\end{equation}
For $n=3,4$, take $X=\mathcal M$ and $K=\{x^0\}$, with $x^0$ in a boundary
patch where $H\le -h_0<0$ if $n=3$ and in a compact ball in $\Omega$ if $n=4$.

For $n\ge 5$, 
fix a unit vector $e_1\in\R^n$, write $v^\perp=v-(v\cdot e_1)e_1$, and set
\[
 X=\{x\in\mathcal M: x_1^\perp=\cdots=x_k^\perp\}.
\]
Ordering the points along $e_1$, the first center and $k-1$ positive gaps give
coordinates, so $\dim X=n+k-1$.

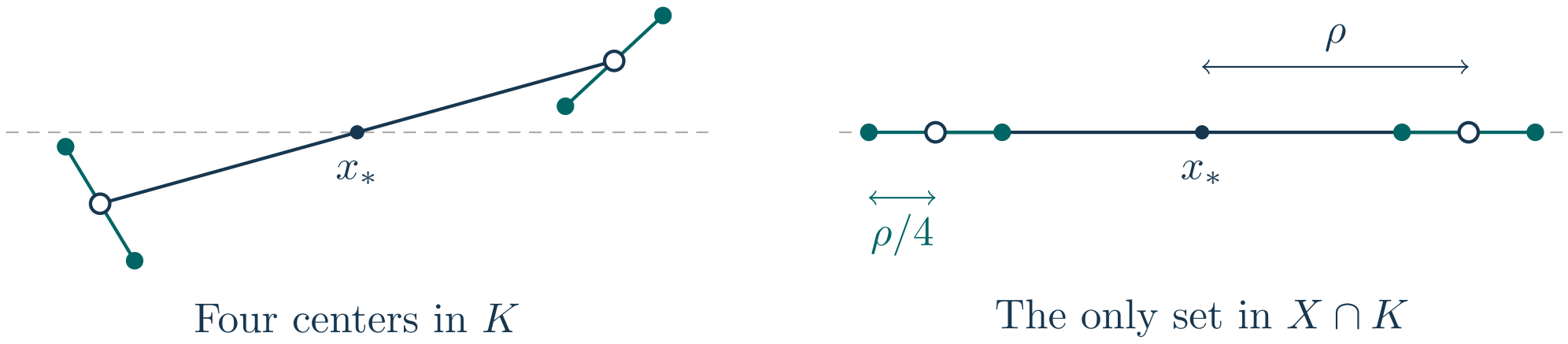
\begin{figure}[htbp]
\centering
\begin{tikzpicture}[x=1cm,y=1cm,font=\small]
  \begin{scope}
    \draw[gray!65,densely dashed] (-2.95,0)--(2.95,0);
    \draw[ink,line width=.8pt] (-2.16,-.6)--(0,0)--(2.16,.6);
    \draw[sea,thick] (-2.45,-.121)--(-1.87,-1.079)
                         (1.75,.219)--(2.57,.981);
    \fill[ink] (0,0) circle(1.7pt) node[below=3pt] {$x_*$};
    \foreach \x/\y in {-2.16/-.6,2.16/.6}
       \draw[draw=ink,fill=white,thick] (\x,\y) circle(2.3pt);
    \foreach \x/\y in {-2.45/-.121,-1.87/-1.079,1.75/.219,2.57/.981}
       \fill[sea] (\x,\y) circle(2.1pt);
    \node[ink] at (0,-1.56) {Four centers in $K$};
  \end{scope}
  \begin{scope}[xshift=7.1cm]
    \draw[gray!65,densely dashed] (-3.05,0)--(3.05,0);
    \draw[ink,line width=.8pt] (-2.24,0)--(2.24,0);
    \draw[sea,thick] (-2.8,0)--(-1.68,0) (1.68,0)--(2.8,0);
    \fill[ink] (0,0) circle(1.7pt) node[below=3pt] {$x_*$};
    \foreach \x in {-2.24,2.24} \draw[draw=ink,fill=white,thick] (\x,0) circle(2.3pt);
    \foreach \x in {-2.8,-1.68,1.68,2.8} \fill[sea] (\x,0) circle(2.1pt);
    \draw[ink,<->] (0,.55)--(2.24,.55) node[midway,above] {$\rho$};
    \draw[sea,<->] (-2.8,-.55)--(-2.24,-.55) node[midway,below] {$\rho/4$};
    \node[ink] at (0,-1.56) {The only set in $X\cap K$};
  \end{scope}
\end{tikzpicture}
\caption{Two splits for $k=4$. The open circles mark the first pair of children.
The four endpoints of the short segments are the centers.}
\label{fig:split}
\end{figure}

For $B_{2\rho}(x_*)\Subset\Omega$, set $\rho_l=4^{-l}\rho$ for
$0\le l\le j-1$. Starting from $x_*$ at depth $0$, replace each depth-$l$
node $c$ by
\begin{equation}\label{tree:split}
 c-\rho_l\omega_c \quad\text{and}\quad c+\rho_l\omega_c,
\end{equation}
with $\omega_c\in\mathbb S^{n-1}$ varying independently at the $k-1$ internal
nodes. Let $K$ be the family of unordered $k$-tuples of leaves at
depth $j$, shown in Figure~\ref{fig:split}. Since
$\rho_0+\cdots+\rho_{j-1}<4\rho/3$, all leaves lie in
$B_{4\rho/3}(x_*)\Subset\Omega$.

Below any depth-$l$ node, each leaf lies within distance
$\rho_{l+1}+\cdots+\rho_{j-1}<\rho_l/3$ of its depth-$(l+1)$ child, so two
leaves $y_i,y_{i'}$ below that node satisfy
\[
 \begin{cases}
  |y_i-y_{i'}|\le 2\rho_l/3 & \text{below the same child},\\
  |y_i-y_{i'}|\ge 4\rho_l/3 & \text{below different children}.
 \end{cases}
\]
Leaves sharing a depth-$(j-1)$ parent have distance $2\rho_{j-1}$, while other
pairs separate at some depth $l\le j-2$ and have distance at least
$4\rho_l/3>2\rho_{j-1}$. Every $y\in K$ thus satisfies
\begin{equation}\label{tree:distance}
 \min_{i\ne i'}|y_i-y_{i'}|=2\rho_{j-1}=\frac{8\rho}{k^2}.
\end{equation}

At depth $l$, since $2\rho_l/3<\rho_l<4\rho_l/3$, the test
$|y_i-y_{i'}|<\rho_l$ splits the leaves below a node $c$ into its two child
subtrees. By \eqref{tree:split}, their centroids $c_-,c_+$ determine
\begin{align*}
 c&=\frac{c_++c_-}{2},\\*
 \omega_c&=\frac{c_+-c_-}{2\rho_l},
\end{align*}
recovering the tree up to child-subtree swaps. These swaps generate a finite
group acting freely on $(\mathbb S^{n-1})^{k-1}$, since any nontrivial swap
reverses $\omega_c$ at a node of minimal depth. The quotient maps bijectively
onto $K$, and in local labels the strict gap keeps each partition locally
constant, giving a smooth local left inverse. Thus $K\subset\mathcal M$ is a
compact $(k-1)(n-1)$-manifold without boundary.

If $y\in X\cap K$, collinearity puts all centroids on the line through $x_*$
parallel to $e_1$, forcing $\omega_c=\pm e_1$ at every node and leaving the
unique configuration
\[
 x^0=\left\{x_*+\left(\sum_{l=0}^{j-1}\sigma_l\rho_l\right)e_1:
                  \sigma_l\in\{-1,1\}\right\}.
\]
At $x^0$, tangent vectors to $K$ vary each $\omega_c=\pm e_1$ orthogonally to
$e_1$ with fixed mean $x_*$. Identifying $T_{x^0}\mathcal M$ with $(\R^n)^k$
in local labels as in \cite[\S6]{Matschke} yields
\begin{align*}
 T_{x^0}K&\subset\left\{x'\in(\R^n)^k:
           x'_i=(x'_i)^\perp\text{ for all }i,\ \sum_{i=1}^k x'_i=0\right\},\\*
 T_{x^0}X&=\left\{x'\in(\R^n)^k: (x'_1)^\perp=\cdots=(x'_k)^\perp\right\}.
\end{align*}
Hence $T_{x^0}X\cap T_{x^0}K=\{0\}$, and \eqref{tree:transverse} follows from
\[
 \dim X+\dim K=(n+k-1)+(k-1)(n-1)=nk=\dim\mathcal M.
\]

Throughout Sections~\ref{tree}--\ref{ex:conclusion}, write $B_R=B_R(0)$ and
$\|v\|_{\sigma,D}=\|v\|_{L^\sigma(D)}$, omitting $D$ when $D=\Omega$. Set
$a=(n-2)/2$ and $q=2n/(n+2)$, so $(p-1)q=p$ and $(p-2)n/2=p$. For $s,t\ge 0$,
\begin{equation}\label{eq:power}
 |s^\alpha-t^\alpha|\le
 \begin{cases}
  |s-t|^\alpha, & 0<\alpha\le 1,\\
  \alpha(s+t)^{\alpha-1}|s-t|, & \alpha>1.
 \end{cases}
\end{equation}
Since $|s_+-t_+|\le |s-t|$, \eqref{eq:power} and H\"older's inequality give
continuity of $u\mapsto u_+^{p-1}$ from $L^p$ to $L^q$ and
$u\mapsto u_+^{p-2}$ from $L^p$ to $L^{n/2}$. By Sobolev embedding,
$J\in C^2(\HH)$ with
\begin{equation}\label{ex:variation}
 \begin{aligned}
  J'(u)[v]&=\ip{u}{v}-\int_\Omega u_+^{p-1}v,\\
  J''(u)[v,w]&=\ip{v}{w}-(p-1)\int_\Omega u_+^{p-2}vw.
 \end{aligned}
\end{equation}

For $f\in L^q(\Omega)$, let $Tf\in\HH$ be the Riesz representative satisfying
\[
 \ip{Tf}{v}=\int_\Omega fv\quad (v\in\HH),
\]
so $\nn{Tf}\le C\|f\|_q$ and $\nabla J(u)=u-T(u_+^{p-1})$. The projected bubble
\eqref{P-bubble} is $P_{\delta,x}=T(U_{\delta,x}^{p-1})$; in a local
orthonormal frame on $M$, define
\[
 Z_{\delta,x}=\big(\delta\partial_\delta P_{\delta,x},\,
                  \delta\nabla_x^M P_{\delta,x}\big).
\]
For $\delta>0$, $(\delta,x)\mapsto P_{\delta,x}$ is smooth, and the strong
maximum principle gives $P_{\delta,x}>0$ on $\overline\Omega$.

Set $\mu=1$ for $n=3$ and $\mu=2$ for $n\ge 4$. For $\xi=(x,d,b)$ with
$x\in X$, $d>0$, and $b\in\R^k$, set $s=(d/k)^{1/\mu}$ and
\begin{equation}\label{tree:initial}
 \Phi(\xi)=\sum_{i=1}^k(1+b_i)P_{s,x_i},
\end{equation}
so $d=ks$ if $n=3$ and $d=ks^2$ if $n\ge 4$. Fix $d_0>0$ and set
\[
 Y=\left\{z=(y,\delta): y\in K,\ \delta_i>0,\ \sum_{i=1}^k\delta_i^\mu=d_0\right\},
\]
with $b_i$ moving with $x_i$ and $\delta_i$ with $y_i$ under relabeling. For
$z=(y,\delta)\in Y$, write $U_i=U_{\delta_i,y_i}$, $P_i=P_{\delta_i,y_i}$,
$Z_i=Z_{\delta_i,y_i}$, and
\begin{align*}
 W(z)&=\sum_{i=1}^k P_i,\\*
 Q(z)&=(P_i,Z_i)_{1\le i\le k}\colon\R^{(m+2)k}\longrightarrow\HH,
\end{align*}
with adjoint $Q(z)^*\colon\HH\to\R^{(m+2)k}$. Differentiating the definition
of $P_i$ shows that $Q(z)^*w=0$ if and only if, for each $1\le i\le k$,
\[
 \begin{cases}
  \displaystyle\int_\Omega U_i^{p-1}w=0,\\[6pt]
  \displaystyle\int_\Omega \delta_i\partial_{\delta_i}(U_i^{p-1})w=0,\\[6pt]
  \displaystyle\int_\Omega \delta_i\nabla_{y_i}^M(U_i^{p-1})w=0.
 \end{cases}
\]
For $r>0$, define the fiber
\[
 \mathcal F_{d_0}=\{W(z)+w: z\in Y,\ Q(z)^*w=0,\ \nn w<r\}.
\]

Set $\xi^0=(x^0,d_0,0)$ and $z^0=(x^0,\delta^0)\in Y$ with
$\delta^0_i=(d_0/k)^{1/\mu}$ for each $i$.

\begin{proposition}\label{tree:degree}
Let $A\subset X\times(0,\infty)\times\R^k$ be relatively compact and open with
$\xi^0\in A$, and let $h_t\colon\overline A\to\HH$, $t\in[0,1]$, be continuous
with $h_0=\Phi$ on $\overline A$ and $h_t=\Phi$ on $\partial A$. Assume:
\begin{itemize}
 \item[(i)] $Q(z)^*Q(z)$ is invertible and $\nn{P_i}\ge c_1>0$ for all
 $z\in Y$ and $1\le i\le k$;
 \item[(ii)] $Q(z)^*(\Phi(\xi)-W(z))=0$ with $\nn{\Phi(\xi)-W(z)}\le r$ in
 $\overline A\times Y$ holds only at $(\xi^0,z^0)$;
 \item[(iii)] on $[0,1]\times\overline A\times Y$, $Q(z)^*(h_t(\xi)-W(z))=0$
 implies
 \begin{equation}\label{tree:wall}
  \nn{h_t(\xi)-W(z)}\ne r.
 \end{equation}
\end{itemize}
Then $h_t(A)\cap\mathcal F_{d_0}\ne\varnothing$ for all $0\le t\le 1$.
\end{proposition}

\begin{proof}
We use degree modulo two \cite[\S4]{Milnor}. In local coordinates, set
$N=(m+2)k$ and
\[
 F_t(\xi,z)=Q(z)^*(h_t(\xi)-W(z))\in\R^N.
\]
Changing labels or frames left-multiplies $Q(z)^*$ by an orthogonal matrix,
preserving the zero set, $|F_t|$, and the rank of $DF_t$ at zeros.

\smallskip\noindent\emph{Step 1. Nondegeneracy of the initial zero.}
By \eqref{tree:transverse},
\[
 \dim A+\dim Y=(\dim X+1+k)+(\dim K+k-1)=mk+2k=N.
\]
At $(\xi^0,z^0)$, $\Phi(\xi^0)=W(z^0)$, so $D(Q^*)$ drops out. Put
$s=(d_0/k)^{1/\mu}$ and take $\xi'=(x',d',b')\in T_{\xi^0}A$,
$z'=(y',\delta')\in T_{z^0}Y$. Since $s'/s=d'/(\mu d_0)$, using the same frame
at $x_i^0=y_i^0$ yields
\[
 DF_0(\xi^0,z^0)[\xi',z']=Q(z^0)^*Q(z^0)
 \left(b'_i,\ \frac{d'}{\mu d_0}-\frac{\delta'_i}{s},\ \frac{x'_i-y'_i}{s}\right)_{i=1}^k.
\]
If this vanishes, invertibility of $Q(z^0)^*Q(z^0)$ gives
\begin{align*}
 b'&=0,\\*
 x'&=y'\in T_{x^0}X\cap T_{x^0}K=\{0\},\\*
 \delta'_i&=\frac{s d'}{\mu d_0}\quad (1\le i\le k).
\end{align*}
Differentiating the constraint on $Y$ gives
\[
 0=\sum_{i=1}^k\mu s^{\mu-1}\delta'_i=\frac{ks^\mu}{d_0}d'=d',
\]
so $\delta'=0$ and $DF_0(\xi^0,z^0)$ is invertible.

\smallskip\noindent\emph{Step 2. Compactness of the zero set.}
Restricting to $[0,t]$ and rescaling reduces to $t=1$. Suppose
$h_1(A)\cap\mathcal F_{d_0}=\varnothing$, reparametrize so $h_t=\Phi$ for
$t\le 1/3$, and set
\[
 Z=\{(t,\xi,z)\in[0,1]\times\overline A\times Y:
     F_t(\xi,z)=0,\ \nn{h_t(\xi)-W(z)}\le r\}.
\]
By~(ii), $Z$ avoids $\partial A$; by \eqref{tree:wall},
$\nn{h_t(\xi)-W(z)}<r$ on $Z$, so $Z\subset[0,1)\times A\times Y$.

On $Z$, positivity of $U_i,P_j$ and $\ip{h_t(\xi)}{P_i}=\ip{W(z)}{P_i}$ yield
\[
 \ip{h_t(\xi)}{P_i}=\nn{P_i}^2+\sum_{j\ne i}\int_\Omega U_i^{p-1}P_j\ge c_1^2.
\]
For $v\in C^\infty(\overline\Omega)$, scaling gives
\begin{align*}
 \nn{P_{\delta,y}}&\le C\|U_{\delta,y}^{p-1}\|_q\le C,\\*
 \big|\ip{v}{P_{\delta,y}}\big|
 &\le \|v\|_\infty\,\delta^a\int_{\R^n}U^{p-1}.
\end{align*}
By density, $P_{\delta,y}\rightharpoonup 0$ as $\delta\to 0$ uniformly in $y$.
If $\delta_i\to 0$ along a sequence in $Z$, compactness of
$[0,1]\times\overline A$ gives a subsequence with $h_t(\xi)\to h_\infty$ in
$\HH$ and the contradiction
\[
 c_1^2\le C\nn{h_t(\xi)-h_\infty}+\big|\ip{h_\infty}{P_i}\big|\longrightarrow 0.
\]
Thus scales on $Z$ stay bounded away from $0$; as $K$ is compact, so is $Z$.

\smallskip\noindent\emph{Step 3. Smooth approximation and perturbation.}
Choose a relatively open neighborhood $V$ of $Z$ in $[0,1]\times A\times Y$
with compact closure $\overline V$ in
\[
 \{(t,\xi,z)\in[0,1)\times A\times Y:\nn{h_t(\xi)-W(z)}<r\}.
\]
Then $\min_{\overline V\setminus V}|F_t|>0$, preserved under small uniform
perturbations of $h$ since $Q^*$ is bounded on $\overline V$.

Since $Q(\tilde z)^*$ maps $\operatorname{im}Q(z)$ onto $\R^N$ for $\tilde z$
near $z$, a finite cover of the compact $Y$-projection of $\overline V$ at
$z_1,\ldots,z_L$ yields a finite-dimensional subspace
\[
 E=\sum_{\ell=1}^L\operatorname{im}Q(z_\ell)\subset\HH
\]
with $Q(z)^*E=\R^N$ on $\overline V$.

Averaging values of $h$ with a smooth partition of unity on sets of small
oscillation yields a smooth $\widetilde h_0$ uniformly close to $h$ on the
$(t,\xi)$-projection of $\overline V$. Fix a smooth $\phi\colon[0,1]\to[0,1]$
with $\phi=0$ on $[0,1/4]$, $\phi>0$ on $(1/4,1]$, and $\phi=1$ on $[1/3,1]$,
and define
\begin{align*}
 \widetilde h_t(\xi)&=(1-\phi(t))\Phi(\xi)+\phi(t)\widetilde h_0(t,\xi),\\*
 \widetilde h_t(\xi)-h_t(\xi)&=\phi(t)\big(\widetilde h_0(t,\xi)-h_t(\xi)\big),
\end{align*}
using $h_t=\Phi$ for $t\le 1/3$; thus $\widetilde h$ stays uniformly close to
$h$ on $\overline V$ with $\widetilde h_t=\Phi$ on $[0,1/4]$.

\smallskip\noindent\emph{Step 4. Contradiction via a one-dimensional manifold.}
For $(t,\xi,z)\in V$ and $\zeta$ in a small ball $B\subset E$ around $0$, set
\[
 G(t,\xi,z,\zeta)=Q(z)^*\big(\widetilde h_t(\xi)+\phi(t)\zeta-W(z)\big),
\]
with $\widetilde h-h$ and $B$ small enough that $|G|>0$ on
$(\overline V\setminus V)\times B$.

At a zero in $V\times B$, if $t\le 1/4$ then $F_0(\xi,z)=0$ with
$\nn{\Phi(\xi)-W(z)}<r$, so~(ii) forces $(\xi,z)=(\xi^0,z^0)$ and Step~1 makes
$D_{(\xi,z)}G=DF_0(\xi^0,z^0)$ invertible, giving surjectivity of $DG$ and its
restriction to $\{t=0\}$. If $t>1/4$, then $D_\zeta G=\phi(t)Q(z)^*|_E$ is
onto $\R^N$. By \cite[\S2]{Milnor}, $G^{-1}(0)$ is a smooth
$(\dim E+1)$-manifold with boundary
\[
 \partial G^{-1}(0)=\{(0,\xi^0,z^0)\}\times B.
\]

The projection $\pi\colon G^{-1}(0)\to B$ is a diffeomorphism on
$\partial G^{-1}(0)$. By Sard's theorem and the regular value lemma
\cite[\S2]{Milnor}, a regular value $\zeta\in B$ of $\pi$ gives a smooth
$1$-manifold
\[
 Z_\zeta=\{(t,\xi,z)\in V:G(t,\xi,z,\zeta)=0\}
\]
with $\partial Z_\zeta=\{(0,\xi^0,z^0)\}$, compact since $|G(\cdot,\zeta)|>0$
on $\overline V\setminus V$. By \cite[Appendix]{Milnor}, a compact
$1$-manifold is a finite union of circles and closed intervals, so
\[
 1=\#\partial Z_\zeta=2\,\#\{\text{interval components of }Z_\zeta\},
\]
a contradiction.
\end{proof}

Below, $k$ is fixed and $d_0\downarrow 0$; the scales satisfy
$\delta_i\le d_0^{1/\mu}$ with unrestricted ratios $\delta_i/\delta_j$.

\begin{lemma}\label{tree:gram}
For fixed $k$, $Q(z)^*Q(z)$ converges uniformly on $Y$ as $d_0\downarrow 0$ to
a block-diagonal matrix with $k$ identical positive-definite blocks. In
particular, there exist $c,C>0$ independent of $k$ and $d_*(k)>0$ such that,
for $0<d_0<d_*(k)$ and $z\in Y$,
\begin{equation}\label{tree:gram-bound}
 c\Id\le Q(z)^*Q(z)\le C\Id,
\end{equation}
and hence $\nn{P_i}\ge\sqrt c$ for all $1\le i\le k$.
\end{lemma}

\begin{proof}
Take $z=(y,\delta)\in Y$ along $d_0\downarrow 0$. By compactness of $K$, in
local labels a subsequence has $y_i$ converging to $k$ distinct points of $M$.

\smallskip\noindent\emph{Step 1. Rescaled charts and limiting equations.}
Set $D=\R^n$ and $\Psi_i(t)=y_i+\delta_i t$ for $n\ge 4$; for $n=3$, set
$D=\R^3_+=\{t_3>0\}$ and define $\Psi_i(t)$ by boundary normal coordinates at
$y_i$ evaluated at $\delta_i t$, using the frame of $Z_i$ and inward normal
$-\nu_{y_i}$. With $O_i=\delta_i^{-1}D\Psi_i(0)$ orthogonal,
$g_i=\delta_i^{-2}(D\Psi_i)^t D\Psi_i$, and $J_i=\sqrt{\det g_i}$, on bounded
subsets of $\overline D$,
\[
 \Psi_i(t)=y_i+\delta_i O_i t+O(\delta_i^2|t|^2),
\]
with $g_i\to\Id$ and $J_i\to 1$ uniformly.

For $v=Tf$ with $\|f\|_q\le C$, set $\widehat v=\delta_i^a v\circ\Psi_i$ and
$\widehat f=\delta_i^{a+2}f\circ\Psi_i$. Sobolev embedding gives, for each
$R>0$ and small $d_0$,
\[
 \|\nabla\widehat v\|_{2,D\cap B_R}
 +\|\widehat v\|_{p,D\cap B_R}
 +\|\widehat f\|_{q,D\cap B_R}\le C,
\]
independent of $R$. Along a diagonal subsequence, for every $R>0$,
$\widehat v\rightharpoonup v_\infty$ in $H^1(D\cap B_R)$,
$\widehat v\to v_\infty$ in $L^2(D\cap B_R)$, and
$\widehat f\rightharpoonup f_\infty$ in $L^q(D\cap B_R)$, with
$\nabla v_\infty\in L^2(D)$ and $v_\infty\in L^p(D)$. Testing with $\delta_i^{-a}\phi\circ\Psi_i^{-1}$,
$\phi\in C_c^\infty(\overline D)$, and sending $d_0\downarrow 0$ yields
\begin{align*}
 \int_D\big(g_i^{-1}\nabla\widehat v\cdot\nabla\phi
          +\lambda\delta_i^2\widehat v\phi\big)J_i
 &=\int_D\widehat f\phi J_i,\\*
 \int_D\nabla v_\infty\cdot\nabla\phi
 &=\int_D f_\infty\phi,
\end{align*}
including the Neumann condition when $n=3$. The difference $w\in L^p(D)$ of two limits for $f_\infty$, reflected evenly
across $\{t_3=0\}$ if $n=3$, is harmonic on $\R^n$. By the mean-value property and H\"older's
inequality,
\[
 |w(t)|=\left|\frac{1}{|B_R(t)|}\int_{B_R(t)}w\right|
 \le |B_R|^{-1/p}\|w\|_{p,\R^n}\longrightarrow 0\quad (R\to\infty),
\]
so $w\equiv 0$ and $f_\infty$ determines $v_\infty$ uniquely.

\smallskip\noindent\emph{Step 2. Weak limit of a general projected bubble.}
Let $v=P_{s,x}$ with $s>0$ and $x\in M$, and set $\sigma_i=s/\delta_i$,
$\zeta_i=O_i^t(x-y_i)/\delta_i$, and $\gamma=|\Psi_i(t)-x|/\delta_i$. Then
\[
 \widehat f(t)=U(0)^{p-1}
     \left(\frac{\sigma_i}{\sigma_i^2+\gamma^2}\right)^{a+2}.
\]
Along a subsequence, in $H^1(D\cap B_R)$ for every $R>0$,
\begin{equation}\label{tree:profile}
 \widehat v\rightharpoonup
 \begin{cases}
  U_{\sigma,\zeta}, & \text{if }\sigma_i\to\sigma\in(0,\infty)\text{ and }\zeta_i\to\zeta,\\
  0, & \text{if }\sigma_i\to 0,\ \sigma_i\to\infty,\text{ or }|\zeta_i|\to\infty.
 \end{cases}
\end{equation}
In the first case, $\gamma\to|t-\zeta|$ and
$\widehat f\to U_{\sigma,\zeta}^{p-1}$ locally uniformly; for $n=3$,
$|x-y_i|=O(\delta_i)$ yields
\[
 |\zeta_{i,3}|=\frac{|(x-y_i)\cdot\nu_{y_i}|}{\delta_i}
 \le C\frac{|x-y_i|^2}{\delta_i}\longrightarrow 0,
\]
so $\zeta_3=0$, $U_{\sigma,\zeta}$ satisfies the Neumann condition, and
$v_\infty=U_{\sigma,\zeta}$ by uniqueness. Otherwise,
\begin{align*}
 \frac{\sigma_i}{\sigma_i^2+\gamma^2}&\le\frac{1}{\sigma_i},\\*
 \frac{\sigma_i}{\sigma_i^2+\gamma^2}
 &\le\min\left\{\frac{1}{2\gamma},\,\frac{\sigma_i}{\gamma^2}\right\}
 \quad (\gamma>0),
\end{align*}
so $\widehat f\to 0$ locally uniformly if $\sigma_i\to\infty$ or
$|\zeta_i|\to\infty$, and pointwise off $\zeta$ if $\sigma_i\to 0$ and
$\zeta_i\to\zeta$. The uniform $L^q$ bound yields $\widehat f\rightharpoonup 0$
locally, hence $v_\infty=0$.

\smallskip\noindent\emph{Step 3. Limits of the columns and inner products.}
Define
\begin{align*}
 z_0(t)&=-aU(t)-t\cdot\nabla U(t),\\*
 z_l(t)&=-\partial_l U(t)\quad (1\le l\le m).
\end{align*}
Differentiating $U_{\delta,y}^{p-1}$ shows that the rescaled sources of
$(P_i,Z_i)$ converge locally uniformly to $U^{p-1}$ and $(p-1)U^{p-2}z_l$ for
$0\le l\le m$; differentiating $-\Delta U_{\delta,y}=U_{\delta,y}^{p-1}$ at
$(1,0)$ and evenness in $t_3$ for $n=3$ identify the column limits as
$U,z_0,\ldots,z_m$.

Let $f_i$ be a column source at $y_i$ with limit $f_\infty$, and let
$v\in\HH$ satisfy $\nn v\le C$ with weak limit $v_\infty$ in $\Psi_i$. Since
$|f_i|\le CU_i^{p-1}$, H\"older and Sobolev give
\[
 \left|\int_{\Omega\setminus B_{R\delta_i}(y_i)} f_i v\right|
 \le C\left(\int_{\R^n\setminus B_R} U^p\right)^{1/q}\longrightarrow 0
 \quad (R\to\infty).
\]
For small $\delta_i$, $\Psi_i(D\cap B_R)$ contains
$\Omega\cap B_{R\delta_i/2}(y_i)$. Using local convergence of
$\widehat f_i,J_i,\widehat v$ on $D\cap B_R$, the tail bound for $R/2$, and
sending $d_0\downarrow 0$ then $R\to\infty$ gives
\[
 \ip{Tf_i}{v}=\int_\Omega f_i v\longrightarrow \int_D f_\infty v_\infty.
\]

\smallskip\noindent\emph{Step 4. Block-diagonal limit and uniform bounds.}
For $j\ne i$, $|y_j-y_i|/\delta_i\to\infty$, so \eqref{tree:profile} applies
to $P_j$ and $Z_j$, whose sources satisfy $|f|\le CU_j^{p-1}$. Off-diagonal
blocks thus vanish by Step~3.

Integrating by parts on $D\cap B_R$ gives each diagonal block the limit
\[
 \left(\int_D\nabla\phi\cdot\nabla\psi\right)_{\phi,\psi\in\{U,z_0,\ldots,z_m\}},
\]
as the integral on $\partial D$ vanishes by evenness in $t_3$ for $n=3$ and on
$D\cap\partial B_R$ is $O(R^{2-n})\to 0$. A linear combination with zero
gradient vanishes by $L^p(D)$ integrability. Reflecting across $\{t_l=0\}$
eliminates each translation coefficient, and $z_0/U$ is nonconstant, so the
block is positive definite.

Let $G_0$ consist of $k$ diagonal copies of this block. Since every sequence
has a subsequence converging to $G_0$, convergence is uniform on $Y$. With $\lambda_0>0$ the least eigenvalue of one block, take $d_*(k)>0$ so
that for $0<d_0<d_*(k)$,
\[
 \|Q(z)^*Q(z)-G_0\|_{\mathrm{op}}
 \le (m+2)k\max_{\alpha,\beta}\big|(Q(z)^*Q(z)-G_0)_{\alpha\beta}\big|
 \le \frac{\lambda_0}{2}.
\]
Because $\lambda_0$ and $\|G_0\|_{\mathrm{op}}$ depend only on one block,
\eqref{tree:gram-bound} holds with $c=\lambda_0/2$ and
$C=2\|G_0\|_{\mathrm{op}}$, giving $\nn{P_i}^2\ge c$.
\end{proof}

\begin{lemma}\label{tree:match}
Fix $k$. For all sufficiently small $d_0>0$, if $z=(y,\delta)\in Y$ and
$\xi=(x,d,b)$ with $x\in X$, $d>0$, and $|b_i|\le 1/2$ for all $1\le i\le k$
satisfy
\[
 Q(z)^*\big(\Phi(\xi)-W(z)\big)=0,
\]
then $(\xi,z)=(\xi^0,z^0)$ in the unordered configuration space.
\end{lemma}

\begin{proof}
Suppose the claim fails along $d_0\downarrow 0$, and put $s=(d/k)^{1/\mu}$. In
local labels, pass to a subsequence with $b_j\to b_j^*\in[-1/2,1/2]$, distinct
limits of the $y_i$, and \eqref{tree:profile} for every pair $(y_i,x_j)$.

\smallskip\noindent\emph{Step 1. Asymptotic matching of centers.}
Fix $i$. If every $P_{s,x_j}$ had zero weak limit in $\Psi_i$, then Step~3 of
Lemma~\ref{tree:gram} and $\ip{\Phi(\xi)}{P_i}=\ip{W(z)}{P_i}$ would give
\[
 0=\lim\ip{\Phi(\xi)}{P_i}=\lim\ip{W(z)}{P_i}=\int_D U^p>0.
\]
Hence some $x_j$ satisfies the first case of \eqref{tree:profile}, with
$s/\delta_i\to\sigma\in(0,\infty)$ and $O_i^t(x_j-y_i)/\delta_i\to\zeta$,
suppressing the index $i$. Since the $y_i$ have distinct limits and
$|x_j-y_i|=O(\delta_i)$, no $x_j$ matches two $y_i$; relabeling $x$, each
$y_i$ matches $x_i$.

\smallskip\noindent\emph{Step 2. Identification of the limiting parameters.}
Dilation and tangent translation preserve $\int_D U^p$, so differentiating
gives $\int_D U^{p-1}z_l=0$ for $0\le l\le m$. Passing to the limit in
$Q(z)^*\Phi(\xi)=Q(z)^*W(z)$ via Step~3 of Lemma~\ref{tree:gram} and dividing
by $p-1$ yields
\begin{align*}
 (1+b_i^*)\int_D U^{p-1}U_{\sigma,\zeta}&=\int_D U^p,\\*
 (1+b_i^*)\int_D U^{p-2}z_l U_{\sigma,\zeta}&=\int_D U^{p-1}z_l=0\quad (0\le l\le m).
\end{align*}
Since $1+b_i^*\ge 1/2$, we may divide the second line by $1+b_i^*$.

For $1\le l\le m$, let $t'$ be the reflection of $t\in D$ across $\{t_l=0\}$.
On $D\cap\{t_l>0\}$, $z_l(t)>0$ and $|t'-\zeta|^2-|t-\zeta|^2=4t_l\zeta_l$.
Since $z_l$ is odd in $t_l$,
\[
 \int_{D\cap\{t_l>0\}}U^{p-2}z_l\big(U_{\sigma,\zeta}(t)-U_{\sigma,\zeta}(t')\big)=0.
\]
The integrand has the sign of $\zeta_l$, forcing $\zeta_l=0$; as $\zeta_3=0$
for $n=3$ by Lemma~\ref{tree:gram}, $\zeta=0$.

For $l=0$, set for $\rho=|t|\ge 0$
\[
 f(\rho)=\frac{U_{\sigma,0}(\rho)}{U(\rho)}
        =\left(\frac{\sigma(1+\rho^2)}{\sigma^2+\rho^2}\right)^a.
\]
Subtracting $f(1)$ inside the integral via $\int_D U^{p-1}z_0=0$ gives
\[
 \int_D U^{p-1}z_0\big(f(|t|)-f(1)\big)=0.
\]
Direct differentiation yields
\begin{align*}
 \frac{z_0(t)}{U(t)}&=a\frac{|t|^2-1}{|t|^2+1},\\*[4pt]
 \frac{f'(\rho)}{f(\rho)}&=\frac{2a\rho(\sigma^2-1)}{(1+\rho^2)(\sigma^2+\rho^2)}.
\end{align*}
Thus $z_0(t)$ and $f(|t|)-f(1)$ share the same sign off $\{|t|=1\}$ if
$\sigma>1$ and opposite signs if $\sigma<1$. Hence $\sigma=1$, and the first
equation gives $b_i^*=0$.

\smallskip\noindent\emph{Step 3. Exact equality.}
By Step~2, $b_i\to 0$, $s/\delta_i\to 1$, and $|x_i-y_i|/\delta_i\to 0$. Write
$x_i=\exp^M_{y_i}(\delta_i\eta_i)$ in the frame of $Z_i$, reducing to
$y_i+\delta_i\eta_i$ for $n\ge 4$, and put
$\theta_i=(b_i,\log(s/\delta_i),\eta_i)$ and $\theta=(\theta_1,\ldots,\theta_k)$,
so $\theta\to 0$.

For $|\beta|+|\tau|+|\eta|\le 1/2$, set
$\phi_i(\eta)=\exp^M_{y_i}(\delta_i\eta)$ and define on $\Omega$
\begin{align*}
 \psi(x')&=\delta_i^2 e^{2\tau}+|x'-\phi_i(\eta)|^2,\\*
 F_i(\beta,\tau,\eta)(x')
 &=(1+\beta)U_{\delta_i e^\tau,\phi_i(\eta)}^{p-1}(x')
 =U(0)^{p-1}(1+\beta)\left(\frac{\delta_i e^\tau}{\psi(x')}\right)^{a+2}.
\end{align*}
In $(\beta,\tau,\eta)$, the chart bounds
$|\phi_i-y_i|+|D\phi_i|\le C\delta_i$ and $|D^2\phi_i|\le C\delta_i^2$ give
$\psi(x')\asymp\delta_i^2+|x'-y_i|^2$ and
\[
 |D\psi|+|D^2\psi|
 \le C\big(\delta_i^2+\delta_i|x'-\phi_i(\eta)|\big)\le C\psi.
\]
Differentiating $F_i$ twice gives $|D^2 F_i|\le CU_i^{p-1}$ on $\Omega$ and
hence
\[
 \|D^2(TF_i)\|\le C\|U_i^{p-1}\|_q\le C.
\]

Since $(TF_i)(0)=P_i$, $D(TF_i)(0)=(P_i,Z_i)$, and $\Phi(\xi)$ is the sum of
$(TF_i)(\theta_i)$ over $1\le i\le k$, Taylor's formula gives
\begin{align*}
 \nn{\Phi(\xi)-W(z)-Q(z)\theta}
 &\le\sum_{i=1}^k\nn{(TF_i)(\theta_i)-P_i-(P_i,Z_i)\theta_i}\\*
 &\le C\sum_{i=1}^k|\theta_i|^2=C|\theta|^2.
\end{align*}
By \eqref{tree:gram-bound}, $\|Q(z)^*\|_{\mathrm{op}}\le\sqrt C$. Since
$Q(z)^*(\Phi(\xi)-W(z))=0$, applying $Q(z)^*$ yields
\[
 c|\theta|\le |Q(z)^*Q(z)\theta|
 =\big|Q(z)^*\big(Q(z)\theta-\Phi(\xi)+W(z)\big)\big|
 \le C|\theta|^2,
\]
with $c,C>0$ independent of $d_0$ for fixed $k$. For $|\theta|<c/C$ this forces
$\theta=0$, so $b=0$, $x=y\in X\cap K=\{x^0\}$, and $\delta_i=s$ for all $i$.
Hence $d=ks^\mu=d_0$, a contradiction.
\end{proof}

\vskip20pt

\section{Energy bounds for the initial family}\label{ex:init}

We establish $k$-independent upper energy bounds for the initial family,
combining single-bubble corrections and a two-bubble interaction bound via
Young's inequality.

Throughout this section and Section~\ref{ex:fiber}, integrals without a domain
are over $\Omega$, and $c,C>0$ depend only on $n$, $\Omega$, and $\lambda$
unless stated otherwise. Define
\[
 L(s)=
 \begin{cases}
  s^{n-2}\log(1/s), & n=3,4,\\
  s^2, & n\ge 5.
 \end{cases}
\]
For $x\in\overline\Omega$ and $0<s<1$, since $-\Delta U_{s,x}=U_{s,x}^{p-1}$
and $P_{s,x}=T(U_{s,x}^{p-1})$, integrating by parts gives, for $f\in\HH$,
\begin{equation}\label{ex:weak}
 \ip{P_{s,x}-U_{s,x}}{f}
 =-\lambda\int U_{s,x}f-\int_{\partial\Omega}f\,\partial_\nu U_{s,x}.
\end{equation}
With $f=U_{s,x}$,
\begin{equation}\label{ex:self}
 \begin{aligned}
  \int U_{s,x}^{p-1}(P_{s,x}-U_{s,x})
  &=\ip{P_{s,x}-U_{s,x}}{U_{s,x}}+\nn{P_{s,x}-U_{s,x}}^2\\
  &=-\lambda\int U_{s,x}^2-\int_{\partial\Omega}U_{s,x}\,\partial_\nu U_{s,x}
   +\nn{P_{s,x}-U_{s,x}}^2.
 \end{aligned}
\end{equation}
Since $\ip{P_{s,x}}{U_{s,x}}=\int U_{s,x}^p$ and $1/2-1/p=1/n$,
\eqref{ex:self} yields
\begin{equation}\label{ex:single-energy}
 J(U_{s,x})=\frac1n\int U_{s,x}^p
            -\frac12\int U_{s,x}^{p-1}(P_{s,x}-U_{s,x})
            +\frac12\nn{P_{s,x}-U_{s,x}}^2.
\end{equation}
Differentiating \eqref{bubble} gives, for $z\in\partial\Omega$,
\begin{equation}\label{ex:flux}
 -\partial_\nu U_{s,x}(z)=(n-2)U(0)s^a
       \frac{(z-x)\cdot\nu_z}{(s^2+|z-x|^2)^{n/2}}.
\end{equation}

\begin{lemma}\label{ex:three}
Let $n=3$ and $x\in\partial\Omega$. Uniformly in $x$ as $s\downarrow 0$,
\begin{equation}\label{ex:point3}
 \begin{aligned}
  \nn{P_{s,x}-U_{s,x}}&\le C\sqrt s,\\
  \int U_{s,x}^6&=\frac{S}{2}+O(s),
 \end{aligned}
\end{equation}
and
\begin{equation}\label{ex:single3}
 \int U_{s,x}^5(P_{s,x}-U_{s,x})=\pi\sqrt 3\,H(x)s\log(1/s)+O(s).
\end{equation}
\end{lemma}

\begin{proof}
By \eqref{bubble}, \eqref{ex:flux}, and $|(z-x)\cdot\nu_z|\le C|z-x|^2$ on
$\partial\Omega$,
\begin{align*}
 U_{s,x}(y)&\le\frac{C\sqrt s}{s+|y-x|}\quad\text{in }\Omega,\\*
 |\partial_\nu U_{s,x}(z)|&\le\frac{C\sqrt s}{s+|z-x|}\quad\text{on }\partial\Omega.
\end{align*}
Since $|y-x|^{-2}$ and $|z-x|^{-4/3}$ are locally integrable in $\R^3$ and
$\R^2$,
\begin{align*}
 \int U_{s,x}^2&\le Cs,\\*
 \|U_{s,x}\|_{6/5}&\le C\|U_{s,x}\|_2\le C\sqrt s,\\*
 \|\partial_\nu U_{s,x}\|_{4/3,\partial\Omega}&\le C\sqrt s.
\end{align*}
In \eqref{ex:weak}, the Sobolev and trace inequalities give, for $f\in\HH$,
\[
 |\ip{P_{s,x}-U_{s,x}}{f}|
 \le C\sqrt s\big(\|f\|_6+\|f\|_{4,\partial\Omega}\big)
 \le C\sqrt s\,\nn f,
\]
so $\nn{P_{s,x}-U_{s,x}}\le C\sqrt s$.

In principal coordinates at $x$ with inward normal as the third axis,
$\partial\Omega$ is the graph $z-x=(y,\varphi(y))$ for $y\in\R^2$,
$\rho=|y|<r_0$, with $\Omega$ above it and uniform $r_0>0$. With principal
curvatures $\kappa_1,\kappa_2$ relative to the inward normal, uniformly in $x$,
\begin{align*}
 \varphi_2(y)&=\frac12(\kappa_1 y_1^2+\kappa_2 y_2^2),\\*
 \varphi(y)&=\varphi_2(y)+O(\rho^3),\\*
 \nabla\varphi(y)&=\nabla\varphi_2(y)+O(\rho^2).
\end{align*}
The tangent half-space holds half the mass of $U_{s,x}^6$, the gap to the graph
has height $O(\rho^2)$, and the exterior tail is $O(s^3)$, proving
\eqref{ex:point3}:
\[
 \left|\int U_{s,x}^6-\frac{S}{2}\right|
 \le Cs^3\left(1+\int_0^{r_0}\frac{\rho^3}{(s^2+\rho^2)^3}\dd\rho\right)
 \le Cs^3+Cs\int_0^\infty\frac{t^3}{(1+t^2)^3}\dd t
 \le Cs.
\]

Using \eqref{ex:point3}, \eqref{ex:flux}, $\int U_{s,x}^2=O(s)$, and
$U(0)^2=\sqrt 3$ in \eqref{ex:self} gives
\[
 \int U_{s,x}^5(P_{s,x}-U_{s,x})=\sqrt 3\,s\int_{\partial\Omega}
 \frac{(z-x)\cdot\nu_z}{(s^2+|z-x|^2)^2}\dd\sigma_z+O(s).
\]
On the graph, $\sqrt{1+|\nabla\varphi|^2}$ cancels between $\nu_z$ and
$\dd\sigma_z$, leaving
\[
 (z-x)\cdot\nu_z\,\dd\sigma_z
 =(y\cdot\nabla\varphi-\varphi)\,\dd y=\big(\varphi_2(y)+O(\rho^3)\big)\,\dd y.
\]
As $|z-x|^2=\rho^2+O(\rho^4)$, replacing the integrand on $\{|y|<r_0\}$ by
$\varphi_2(y)/(s^2+\rho^2)^2$ gives error at most
\[
 C\left(\frac{\rho^3}{(s^2+\rho^2)^2}+\frac{\rho^6}{(s^2+\rho^2)^3}\right)
 \le C(\rho^{-1}+1),
\]
whose integral and the exterior contribution are $O(1)$. Since
$H(x)=(\kappa_1+\kappa_2)/2$,
\begin{align*}
 \int_{|y|<r_0}\frac{\varphi_2(y)}{(s^2+|y|^2)^2}\dd y
 &=\int_{\mathbb S^1}\varphi_2(\theta)\dd\theta
   \int_0^{r_0/s}\frac{t^3}{(1+t^2)^2}\dd t\\*
 &=\pi H(x)\log(1/s)+O(1),
\end{align*}
proving \eqref{ex:single3}.
\end{proof}

Substitution into \eqref{ex:single-energy} yields
\begin{equation}\label{ex:J3}
 J(U_{s,x})=e-\frac{\pi\sqrt 3}{2}H(x)L(s)+O(s).
\end{equation}

\begin{lemma}\label{ex:interior}
Let $n\ge 4$. For all sufficiently small $s>0$:
\begin{itemize}
 \item[(i)] if $x\in\Omega$ and $h=\dist(x,\partial\Omega)$ satisfies $h\ge 2s$,
 \begin{equation}\label{ex:diagonal}
  \int U_{s,x}^{p-1}(P_{s,x}-U_{s,x})\ge c(s/h)^{n-2}-CL(s);
 \end{equation}
 \item[(ii)] uniformly on any fixed compact subset of $\Omega$,
 \begin{equation}\label{ex:compact}
  \begin{aligned}
   \int U_{s,x}^p&=S+O(s^n),\\
   \nn{P_{s,x}-U_{s,x}}^2&=o(L(s)),\\
   \int U_{s,x}^{p-1}(P_{s,x}-U_{s,x})&\le -cL(s),
  \end{aligned}
 \end{equation}
 where only the error bounds and $s$-threshold depend on the compact set.
\end{itemize}
\end{lemma}

\begin{proof}
\smallskip\noindent\emph{Step 1. Asymptotics of $\int U_{s,x}^2$.}
For fixed $\rho>0$, radial integration gives
\[
 \int_{B_\rho(x)}U_{s,x}^2=|\mathbb S^{n-1}|U(0)^2 s^2\int_0^{\rho/s}
              \frac{t^{n-1}}{(1+t^2)^{n-2}}\dd t.
\]
As the integrand is $t^{3-n}(1+O(t^{-2}))$,
\[
 2C_n=\lim_{s\downarrow 0}\frac{1}{L(s)}\int_{B_\rho(x)}U_{s,x}^2
 =|\mathbb S^{n-1}|U(0)^2
 \begin{cases}
  1, & n=4,\\[2pt]
  \displaystyle\int_0^\infty\frac{t^{n-1}}{(1+t^2)^{n-2}}\dd t, & n\ge 5.
 \end{cases}
\]
Taking $\rho>\operatorname{diam}\Omega$ gives $\int U_{s,x}^2\le CL(s)$; for
$h$ bounded below, inner and outer balls yield
\begin{equation}\label{ex:L2}
 \int U_{s,x}^2=2C_n L(s)+o(L(s)).
\end{equation}

\smallskip\noindent\emph{Step 2. Lower bound on the boundary flux.}
By \eqref{ex:flux},
\[
 -\int_{\partial\Omega}U_{s,x}\,\partial_\nu U_{s,x}
 =(n-2)U(0)^2 s^{n-2}\int_{\partial\Omega}
     \frac{(z-x)\cdot\nu_z}{(s^2+|z-x|^2)^{n-1}}\dd\sigma_z.
\]
For small $h$, let $\bar x\in\partial\Omega$ be a nearest point to $x$, so
$x=\bar x-h\nu_{\bar x}$. On $\partial\Omega\cap B_h(\bar x)$, $|z-x|\le 2h$
and
\[
 (z-x)\cdot\nu_z=(z-\bar x)\cdot\nu_z+h\nu_{\bar x}\cdot\nu_z
 \ge h-Ch^2\ge \frac{h}{2}.
\]
Since this patch has area at least $ch^{n-1}$ and $s\le h/2$, it contributes
at least
\[
 cs^{n-2}\frac{h\cdot h^{n-1}}{(s^2+4h^2)^{n-1}}\ge c(s/h)^{n-2}.
\]
For the negative part, pick $r_0>0$ so the exterior ball
$B_{r_0}(z+r_0\nu_z)$ misses $\Omega$ for all $z\in\partial\Omega$; then
$|x-z-r_0\nu_z|^2\ge r_0^2$ yields $(z-x)\cdot\nu_z\ge -|z-x|^2/(2r_0)$. On
dyadic annuli of radii $2^\ell h,2^{\ell+1}h$ around $x$, each of area
$O((2^\ell h)^{n-1})$, since $3-n\le -1$ the negative part is at most
\[
 Cs^{n-2}\int_{\partial\Omega}|z-x|^{4-2n}\dd\sigma_z
 \le Cs^{n-2}\sum_{\ell=0}^\infty (2^\ell h)^{3-n}
 \le Ch(s/h)^{n-2}.
\]
For small $h$ this is at most half the positive bound; for $h$ bounded below,
both the boundary term and $(s/h)^{n-2}$ are $O(s^{n-2})=o(L(s))$. Dropping
$\nn{P_{s,x}-U_{s,x}}^2\ge 0$ in \eqref{ex:self} gives \eqref{ex:diagonal}.

\smallskip\noindent\emph{Step 3. Compact interior subsets.}
On a fixed compact subset of $\Omega$, $h$ is bounded below and
\[
 0\le S-\int U_{s,x}^p\le Cs^n\int_h^\infty t^{-n-1}\dd t=O(s^n).
\]
By \eqref{ex:weak}, the Sobolev and trace inequalities, and \eqref{ex:flux},
\begin{align*}
 \nn{P_{s,x}-U_{s,x}}
 &\le C\big(\|U_{s,x}\|_q+\|\partial_\nu U_{s,x}\|_{2,\partial\Omega}\big),\\*
 \|\partial_\nu U_{s,x}\|_{2,\partial\Omega}&=O(s^a).
\end{align*}
For small $\rho>0$, H\"older on $B_\rho(x)\cap\Omega$ with $1/q=1/n+1/2$ and
$U_{s,x}\le Cs^a\rho^{2-n}$ outside give
\[
 \|U_{s,x}\|_q\le C|B_\rho|^{1/n}\|U_{s,x}\|_2+C\rho^{2-n}s^a
 \le C\rho\sqrt{L(s)}+C\rho^{2-n}s^a.
\]
Since $s^{2a}=o(L(s))$,
\[
 \limsup_{s\downarrow 0}\frac{\nn{P_{s,x}-U_{s,x}}}{\sqrt{L(s)}}\le C\rho,
\]
so $\rho\downarrow 0$ yields $\nn{P_{s,x}-U_{s,x}}^2=o(L(s))$. As the boundary
term in \eqref{ex:self} is $O(s^{n-2})=o(L(s))$, \eqref{ex:self} and
\eqref{ex:L2} give
\[
 \int U_{s,x}^{p-1}(P_{s,x}-U_{s,x})=-2C_n\lambda L(s)+o(L(s))\le -cL(s),
\]
proving \eqref{ex:compact}.
\end{proof}

For these interior centers, \eqref{ex:single-energy} yields
\begin{equation}\label{ex:J4}
 J(U_{s,x})=2e+C_n\lambda L(s)+o(L(s)).
\end{equation}

To bound two-bubble interactions uniformly up to $\partial\Omega$, we prove
$P_{s,x_j}(y)\ge cs^a|y-x_j|^{2-n}$ via a Neumann cutoff and a reflected weak
Harnack inequality.

\begin{lemma}\label{ex:interaction}
Let $x_i,x_j\in M$ satisfy $|x_i-x_j|\ge 4s$. For small $s>0$,
\begin{equation}\label{ex:cross}
 \int U_{s,x_i}^{p-1}P_{s,x_j}\ge c\left(\frac{s}{|x_i-x_j|}\right)^{n-2},
\end{equation}
uniformly in $x_i,x_j\in M$.
\end{lemma}

\begin{proof}
Write $P=P_{s,x_j}$ and $\Omega_\rho=B_\rho(x_j)\cap\Omega$.

\smallskip\noindent\emph{Step 1. Integral lower bound via a Neumann cutoff.}
Smoothness of $\partial\Omega$ gives $|\Omega_s|\ge cs^n$, so
\[
 \int_{\Omega_s}U_{s,x_j}^{p-1}\ge cs^{-a-2}|\Omega_s|\ge cs^a.
\]
Fix small $r_0>0$ and $C_0\ge 2$ depending only on $\Omega$. For
$s\le\rho\le r_0$, choose a smooth $0\le\eta\le 1$ on $\overline\Omega$, equal
to $1$ on $\Omega_\rho$ and supported in $\overline\Omega_{C_0\rho}$, with
$\partial_\nu\eta=0$ on $\partial\Omega$ and $|D^2\eta|\le C\rho^{-2}$: use a
radial cutoff in $B_{2\rho}(x_j)$ if $\dist(x_j,\partial\Omega)>2\rho$, and
otherwise a radial cutoff in boundary normal coordinates at a nearest boundary
point, which is even in the normal variable.

Testing $-\Delta P+\lambda P=U_{s,x_j}^{p-1}$ with $\eta$ and integrating by
parts twice yields
\begin{equation}\label{ex:avg}
 cs^a\le\int\eta U_{s,x_j}^{p-1}
  =\int P(-\Delta\eta+\lambda\eta)
  \le C\rho^{-2}\int_{\Omega_{C_0\rho}}P.
\end{equation}

\smallskip\noindent\emph{Step 2. Weak Harnack inequality up to the boundary.}
Shrinking $r_0>0$ if needed, we claim that for $y_0\in\overline\Omega$ and
$0<\rho\le r_0$,
\begin{equation}\label{ex:harnack}
 \inf_{B_{2\rho}(y_0)\cap\Omega}P
 \ge c\rho^{-n}\int_{B_{C_0\rho}(y_0)\cap\Omega}P.
\end{equation}
Here $P>0$ and $-\Delta P+\lambda P\ge 0$. If
$\dist(y_0,\partial\Omega)>8C_0\rho$, then $B_{8C_0\rho}(y_0)\subset\Omega$,
so \cite[Theorem~8.18]{GT} with exponent $1<n/(n-2)$ gives \eqref{ex:harnack}.

Otherwise, write $P$ as $\widetilde P$ in boundary normal coordinates
$t=(t',t_n)$ at a nearest boundary point, with metric $g$ and
$J_g=\sqrt{\det g}$. For nonnegative $\phi$ supported in the chart up to
$\{t_n=0\}$,
\[
 \int_{t_n>0}\big(J_g g^{-1}\nabla\widetilde P\cdot\nabla\phi
   +\lambda J_g\widetilde P\phi\big)\dd t\ge 0.
\]
Both $B_{2\rho}(y_0)\cap\Omega$ and $B_{C_0\rho}(y_0)\cap\Omega$ map into
$B_{\tilde\rho}(0)$ with $\tilde\rho=CC_0\rho$; shrink $r_0$ so
$B_{4\tilde\rho}(0)$ lies in the chart. Since $g_{ln}=0$ for $l<n$, even
reflection of $\widetilde P,g,J_g$ across $\{t_n=0\}$ tested with
$\phi(t',t_n)+\phi(t',-t_n)$ gives the supersolution inequality on
$B_{4\tilde\rho}(0)$ with uniform ellipticity and rescaled zeroth-order term
$O(\lambda\tilde\rho^2)$. Applying \cite[Theorem~8.18]{GT} on
$B_{\tilde\rho}(0)$ inside $B_{4\tilde\rho}(0)$ and uniform bounds on $J_g$
yield \eqref{ex:harnack}.

\smallskip\noindent\emph{Step 3. Global lower bound and interaction estimate.}
By \eqref{ex:harnack} at $y_0=x_j$ and \eqref{ex:avg},
\[
 \inf_{\Omega_{2\rho}}P\ge cs^a\rho^{2-n}\quad (s\le\rho\le r_0).
\]
Cover $\overline\Omega$ by finitely many balls $B_\alpha=B_{r_0/4}(q_\alpha)$
with $q_\alpha\in\overline\Omega$, and set $\Omega_\alpha=B_\alpha\cap\Omega$.
Any $\Omega_\alpha$ containing $x_j$ lies in $\Omega_{2r_0}$, where
$P\ge cs^a$. For overlapping $\Omega_\alpha,\Omega_\beta$, applying
\eqref{ex:harnack} at $q_\beta$ with $\rho=r_0/8$ and $C_0\ge 2$ yields
\[
 \inf_{\Omega_\beta}P
 \ge cr_0^{-n}\int_{B_{C_0 r_0/8}(q_\beta)\cap\Omega}P
 \ge cr_0^{-n}\int_{\Omega_\beta}P
 \ge cr_0^{-n}|\Omega_\alpha\cap\Omega_\beta|\inf_{\Omega_\alpha}P.
\]
Iterating along overlap chains in connected $\Omega$ gives
$\inf_\Omega P\ge cs^a$.

Set $\tau=|x_i-x_j|\ge 4s$. Combining both cases gives
\[
 \inf_{\Omega_{2\tau}}P\ge cs^a\tau^{2-n},
\]
since $\tau\le\operatorname{diam}\Omega$ when $\tau>r_0$. Because
$B_s(x_i)\cap\Omega\subset\Omega_{2\tau}$,
\[
 \int U_{s,x_i}^{p-1}P
 \ge cs^a\tau^{2-n}\int_{B_s(x_i)\cap\Omega}U_{s,x_i}^{p-1}
 \ge cs^{2a}\tau^{2-n},
\]
giving \eqref{ex:cross} as $2a=n-2$.
\end{proof}

Writing $u=\Phi(\xi)=Tf$ and applying Young's inequality moves the
nonlinearity from $u^p$ to $f^q$ with $q=2n/(n+2)<2$. Concavity of
$t\mapsto t^q/q-t^2/2$ at $t=1$ then yields $-cb_i^2$, while subadditivity of
$t\mapsto t^{q-1}$ splits $f^q-\sum f_i^q$ into $k$-independent pairwise
errors dominated by $-c(s/|x_i-x_j|)^{n-2}$. Write
$h_i=\dist(x_i,\partial\Omega)$.

\begin{lemma}\label{ex:initial-bound}
There exists $R\ge 4$, independent of $k$, such that for small
$s=(d/k)^{1/\mu}$, whenever $|b_i|\le 1/2$, $|x_i-x_j|\ge Rs$ for $i\ne j$, and
$h_i\ge Rs$ when $n\ge 4$, the function $\Phi=\Phi(x,d,b)$ in
\eqref{tree:initial} satisfies
\begin{equation}\label{ex:upper}
 \begin{aligned}
  J(\Phi)-kE_0
  &\le CkL(s)-c\sum_{i=1}^k b_i^2\\
  &\quad -c\sum_{i<j}\left(\frac{s}{|x_i-x_j|}\right)^{n-2}
        -c\sum_{i=1}^k\left(\frac{s}{h_i}\right)^{n-2},
 \end{aligned}
\end{equation}
where the last sum is omitted when $n=3$.
\end{lemma}

\begin{proof}
\smallskip\noindent\emph{Step 1. Application of Young's inequality.}
Set $t_i=1+b_i\in[1/2,3/2]$, $U_i=U_{s,x_i}$, $P_i=P_{s,x_i}$,
$f_i=t_i U_i^{p-1}$, and $f=\sum_{i=1}^k f_i$, so $u=\Phi=Tf>0$. By Young's
inequality,
\[
 \nn u^2=\int fu\le\frac1q\int f^q+\frac1p\int u^p.
\]
Since $\int f_i Tf_j=\int f_j Tf_i$, we obtain
\begin{equation}\label{ex:young}
 \begin{aligned}
  J(u)&\le\frac1q\int f^q-\frac12\int fTf\\
  &=\sum_{i=1}^k\left(\frac1q\int f_i^q-\frac12\int f_iTf_i\right)\\
  &\quad+\frac1q\int\left(f^q-\sum_{i=1}^k f_i^q\right)
    -\sum_{i<j}t_i t_j\int U_i^{p-1}P_j.
 \end{aligned}
\end{equation}

\smallskip\noindent\emph{Step 2. Single-bubble contributions.}
Put $g(t)=t^q/q-t^2/2$. Since $(p-1)q=p$, each diagonal term in
\eqref{ex:young} equals
\[
 \frac1q\int f_i^q-\frac12\int f_iTf_i
 =g(t_i)\int U_i^p-\frac{t_i^2}{2}\int U_i^{p-1}(P_i-U_i).
\]
As $g'(t)=t^{q-1}(1-t^{2-q})$, $g(1)=1/n$, and $g''(1)=q-2<0$, the quotient
$[g(1)-g(t)]/(t-1)^2$ is positive and continuous on $[1/2,3/2]$, so
$g(1)-g(t_i)\ge cb_i^2$. By \eqref{ex:point3} for $n=3$ and
$B_s(x_i)\subset\Omega$ for $n\ge 4$, $\int U_i^p\ge c$, while
$\int U_i^p\le S/2+Cs$ if $n=3$ and $\int U_i^p\le S=nE_0$ if $n\ge 4$, giving
\[
 g(t_i)\int U_i^p
 =\frac1n\int U_i^p-\big(g(1)-g(t_i)\big)\int U_i^p
 \le E_0+CL(s)-cb_i^2.
\]
Combining with \eqref{ex:single3} and \eqref{ex:diagonal} gives
\[
 \frac1q\int f_i^q-\frac12\int f_iTf_i
 \le E_0+CL(s)-cb_i^2-c(s/h_i)^{n-2},
\]
without the last term when $n=3$.

\smallskip\noindent\emph{Step 3. Pairwise interactions.}
We first prove
\begin{equation}\label{ex:pairwise}
 0\le f^q-\sum_{i=1}^k f_i^q
 \le q\sum_{i<j}\min\{f_i^{q-1}f_j,f_j^{q-1}f_i\}.
\end{equation}
At any point, reorder so $f_1\ge\cdots\ge f_k$, and set
$F_{j-1}=f_1+\cdots+f_{j-1}$. Since $0<q-1<1$, subadditivity of
$t\mapsto t^{q-1}$ gives
\begin{align*}
 0\le(F_{j-1}+f_j)^q-F_{j-1}^q-f_j^q
 &=q\int_0^{f_j}\big[(F_{j-1}+t)^{q-1}-t^{q-1}\big]\dd t\\*
 &\le q\int_0^{f_j}F_{j-1}^{q-1}\,\dd t
  =qf_j F_{j-1}^{q-1}
  \le q\sum_{i<j}f_j f_i^{q-1}.
\end{align*}
Since $f_j f_i^{q-1}\le f_i f_j^{q-1}$ for $i<j$, summing over $j\ge 2$ proves
\eqref{ex:pairwise}.

Fix $i<j$ and $\tau=|x_i-x_j|$. Where $\rho=|y-x_i|\le |y-x_j|$,
$(p-1)(q-1)=1$ bounds the minimum in \eqref{ex:pairwise} by $CU_i U_j^{p-1}$,
and $|y-x_j|\ge\max\{\tau/2,\rho\}$ yields
\begin{align*}
 U_i(y)&\le Cs^a\rho^{2-n},\\*
 U_j(y)^{p-1}&\le Cs^{a+2}\max\{\tau/2,\rho\}^{-n-2}.
\end{align*}
Polar integration about $x_i$ gives
\[
 \int_{\{|y-x_i|\le |y-x_j|\}\cap\Omega}U_i U_j^{p-1}\dd y
 \le Cs^n\left(\tau^{-n-2}\int_0^\tau\rho\,\dd\rho
   +\int_\tau^\infty\rho^{-n-1}\dd\rho\right)
 \le C(s/\tau)^n,
\]
and swapping $i,j$ covers the other half. By $t_i t_j\ge 1/4$ and
Lemma~\ref{ex:interaction}, $-t_i t_j\int U_i^{p-1}P_j$ is at most
$-c(s/\tau)^{n-2}$. Fixing $R\ge 4$ with $CR^{-2}\le c/2$, for $\tau\ge Rs$
the pair $(i,j)$ gives at most
\[
 C(s/\tau)^n-c(s/\tau)^{n-2}\le -\frac{c}{2}(s/\tau)^{n-2}.
\]
Summing in \eqref{ex:young} yields \eqref{ex:upper}.
\end{proof}

Increase $R$ if needed so $R>2\operatorname{diam}\Omega+4$. Set $s_+=k^{-2}$
for $n=3,4$, $s_+=k^{-1}$ for $n\ge 5$, and $0<s_-<s_+$. Let $A$ be the set of
$(x,d,b)$ with $x\in X$ and $s=(d/k)^{1/\mu}$ satisfying
\begin{equation}\label{ex:open}
 \begin{aligned}
  s_-<s&<s_+,\\
  |b_i|&<1/2\quad (1\le i\le k),\\
  |x_i-x_j|&>Rs\quad (1\le i<j\le k),\\
  h_i&>Rs\quad (1\le i\le k,\ n\ge 4).
 \end{aligned}
\end{equation}
On $\overline A$, $s\ge s_->0$ keeps centers separated and, for $n\ge 4$, away
from $\partial\Omega$; collinearity for $n\ge 5$ is closed, so $A$ is
relatively compact in $X\times(0,\infty)\times\R^k$.
Section~\ref{ex:conclusion} chooses $s_-$ so $A\ne\varnothing$.

\begin{proposition}\label{ex:initial-max}
Set $\eta_k=CkL(s_+)$. For all large $k$ and every $s_-\in(0,s_+)$ with
$A\ne\varnothing$, $\eta_k\to 0$ as $k\to\infty$ and
\begin{equation}\label{ex:section}
 \begin{aligned}
  \max_{\overline A}J\circ\Phi&\le kE_0+\eta_k,\\
  \max_{\partial A}J\circ\Phi&\le kE_0+CkL(s_-).
 \end{aligned}
\end{equation}
\end{proposition}

\begin{proof}
Since $s\le s_+\to 0$, Lemma~\ref{ex:initial-bound} applies on $\overline A$
for large $k$, $L$ is increasing on $(0,s_+]$, and
\[
 kL(s_+)=
 \begin{cases}
  2k^{-1}\log k, & n=3,\\
  2k^{-3}\log k, & n=4,\\
  k^{-1}, & n\ge 5,
 \end{cases}
\]
so $\eta_k=CkL(s_+)\to 0$. By \eqref{ex:upper}, $J(\Phi)-kE_0\le CkL(s)$,
giving the first bound in \eqref{ex:section}.

On $\partial A$, some constraint in \eqref{ex:open} is an equality, so
\eqref{ex:upper} gives
\[
 J(\Phi)-kE_0\le
 \begin{cases}
  CkL(s_-), & s=s_-,\\
  \eta_k-c/4, & |b_i|=1/2,\\
  \eta_k-cR^{2-n}, & |x_i-x_j|=Rs\text{ or }h_i=Rs\ (n\ge 4).
 \end{cases}
\]
The last two bounds are negative for large $k$.

It remains to check $s=s_+$. For $n=3,4$, every distance is at most
$\operatorname{diam}\Omega$, so
\[
 \sum_{i<j}\left(\frac{s_+}{|x_i-x_j|}\right)^{n-2}
 \ge\binom{k}{2}\left(\frac{s_+}{\operatorname{diam}\Omega}\right)^{n-2}
 \ge ck^2 s_+^{n-2}.
\]
Inserting this into \eqref{ex:upper} yields
\[
 J(\Phi)-kE_0\le k^2 s_+^{n-2}\left(C\frac{2\log k}{k}-c\right)<0
\]
for large $k$. For $n\ge 5$, ordering the collinear centers along their line
excludes $s=s_+=k^{-1}$ on $\overline A$: since $k\ge 2$ and
$R>2\operatorname{diam}\Omega+4$,
\[
 \operatorname{diam}\Omega\ge |x_k-x_1|
 =\sum_{i=1}^{k-1}|x_{i+1}-x_i|
 \ge (k-1)Rs_+=(1-1/k)R\ge\frac{R}{2}>\operatorname{diam}\Omega,
\]
a contradiction. This proves \eqref{ex:section}.
\end{proof}

\vskip20pt

\section{Lower bound on the fibers}\label{ex:fiber}

This section proves the main estimate of the paper, a uniform lower bound for
$J$ on each fiber $\mathcal F_{d_0}$. Two difficulties arise: the scale
constraint on $Y$ forces every $\delta_i$ to be small while leaving the ratios
$\delta_i/\delta_j$ unrestricted, and both the radius $r$ and constant $c$ must
be independent of $k$ so that the boundary term $cr^2$ stays above
$\eta_k\to 0$.

For $z=(y,\delta)\in Y$, recall $W=W(z)$ from Section~\ref{tree} and set
\begin{align*}
 V&=\sum_{i=1}^k U_i,\\*
 \Sigma&=\sum_{i=1}^k L(\delta_i).
\end{align*}

\begin{proposition}\label{ex:target}
There exist constants $r,c>0$, independent of $k$, with the following
property. For each $k$ there is a threshold $d_*(k)>0$ such that, whenever
$0<d_0<d_*(k)$, $z=(y,\delta)\in Y$, and $w\in\HH$ satisfies $Q(z)^*w=0$ and
$\nn w\le r$,
\begin{equation}\label{ex:fiberlower}
 J(W(z)+w)\ge kE_0+c\sum_{i=1}^k L(\delta_i)+c\nn w^2.
\end{equation}
\end{proposition}

\begin{proof}[Proof of Proposition~\ref{ex:target}]
Fix $k$. Throughout the proof, error bounds are uniform on $Y$ as
$d_0\downarrow 0$, and $C_k$ may depend on $k$.

\smallskip\noindent\emph{Step 1. Energy and first variation at $W$.}
We first prove that, for a constant $c_0>0$ independent of $k$,
\begin{equation}\label{ex:first}
 \begin{aligned}
  J(W)&\ge kE_0+c_0\Sigma-o(\Sigma),\\
  \|J'(W)\|_{\HH'}&=o(\sqrt\Sigma).
 \end{aligned}
\end{equation}
For $n=3$ we have $H(y_i)\le -h_0<0$, while for $n\ge 4$ the centers lie in a
fixed compact subset of $\Omega$. By \eqref{ex:J3} and \eqref{ex:J4},
\[
 J(U_i)-E_0=
 \begin{cases}
  -\frac{\pi\sqrt 3}{2}H(y_i)L(\delta_i)+O(\delta_i), & n=3,\\[2pt]
  C_n\lambda L(\delta_i)+o(L(\delta_i)), & n\ge 4.
 \end{cases}
\]
Summing over $i$ and using \eqref{ex:point3} and \eqref{ex:compact}, since
$\delta_i=o(L(\delta_i))$ when $n=3$, yield $c_0>0$ independent of $k$ with
\begin{align*}
 \sum_{i=1}^k J(U_i)&\ge kE_0+c_0\Sigma,\\*
 \nn{W-V}^2&\le k\sum_{i=1}^k\nn{P_i-U_i}^2=o(\Sigma).
\end{align*}
Although the ratios $\delta_i/\delta_j$ are unrestricted,
$\delta_i^{n-2}=o(L(\delta_i))$ uniformly and Cauchy--Schwarz gives
\[
 \frac{\big(\sum_{i=1}^k\delta_i^a\big)^2}{\Sigma}
 \le k\sup_{0<s\le d_0^{1/\mu}}\frac{s^{n-2}}{L(s)}
 =\begin{cases}
  k\mu/\log(1/d_0), & n=3,4,\\
  k d_0^{(n-4)/2}, & n\ge 5,
 \end{cases}
\]
which vanishes as $d_0\downarrow 0$, keeping all pairwise interactions
$o(\Sigma)$.

Compactness of $K$ gives $\rho_k>0$ so the sets
$\Omega_i=B_{\rho_k}(y_i)\cap\Omega$ are disjoint for $y\in K$. By
\eqref{bubble}, $U_i(x)$ and $|\nabla U_i(x)|$ are bounded by
$C\delta_i^a|x-y_i|^{2-n}$ and $C\delta_i^a|x-y_i|^{1-n}$, and
$\int U_i^{p-1}\le C\delta_i^a$ by scaling, so
\begin{align*}
 \sup_{\Omega\setminus\Omega_i}(U_i+|\nabla U_i|)&\le C_k\delta_i^a,\\*
 \int(U_i+|\nabla U_i|+U_i^{p-1})&\le C\delta_i^a.
\end{align*}
For $i\ne j$, bounding $U_j,|\nabla U_j|$ on $\Omega_i$ and
$U_i,|\nabla U_i|,U_i^{p-1}$ on $\Omega\setminus\Omega_i$ gives
\[
 |\ip{U_i}{U_j}|+\int U_i^{p-1}U_j\le C_k(\delta_i\delta_j)^a.
\]
Where $U_i=\max_j U_j$, assigning ties to the smallest index, $V\le kU_i$ and
\[
 0\le V^p-\sum_{j=1}^k U_j^p
 \le V^p-U_i^p\le C_k U_i^{p-1}\sum_{j\ne i}U_j.
\]
Integrating over these regions gives
\begin{align*}
 \left|J(V)-\sum_{i=1}^k J(U_i)\right|
 &\le\sum_{i<j}|\ip{U_i}{U_j}|+C_k\sum_{i\ne j}\int U_i^{p-1}U_j\\*
 &\le C_k\left(\sum_{i=1}^k\delta_i^a\right)^2=o(\Sigma).
\end{align*}

For $J'(V)$, since $p-1>1$, convexity and \eqref{eq:power} yield on $\Omega_i$
\[
 0\le V^{p-1}-\sum_{j=1}^k U_j^{p-1}
 \le C\big(U_i^{p-2}(V-U_i)+(V-U_i)^{p-1}\big).
\]
By the exterior bounds above,
\begin{align*}
 \|V-U_i\|_{p,\Omega_i}&\le C_k\sum_{j\ne i}\delta_j^a,\\*
 \sup_{\Omega\setminus\bigcup_{i=1}^k\Omega_i}V&\le C_k\sum_{i=1}^k\delta_i^a.
\end{align*}
Applying H\"older's inequality on each $\Omega_i$ with $1/q=2/n+1/p$ and
$\|U_i^{p-2}\|_{n/2}\le C$, since $p-1>1$ and $\delta_i\to 0$, gives
\[
 \left\|V^{p-1}-\sum_{i=1}^k U_i^{p-1}\right\|_q
 \le C_k\sum_{i=1}^k\delta_i^a=o(\sqrt\Sigma).
\]
Since $\ip{P_i}{\phi}=\int U_i^{p-1}\phi$ for $\phi\in\HH$, Sobolev's
inequality yields
\begin{align*}
 J'(V)[\phi]&=\ip{V-W}{\phi}-\int\left(V^{p-1}-\sum_{i=1}^k U_i^{p-1}\right)\phi,\\*
 \|J'(V)\|_{\HH'}
 &\le\nn{V-W}+C\left\|V^{p-1}-\sum_{i=1}^k U_i^{p-1}\right\|_q
 =o(\sqrt\Sigma).
\end{align*}
On the segment between $V$ and $W$, Sobolev and \eqref{ex:variation} give
$\|u\|_p+\|J''(u)\|\le C_k$, so Taylor's formula yields
\begin{align*}
 |J(W)-J(V)|&\le\|J'(V)\|_{\HH'}\nn{W-V}+C_k\nn{W-V}^2=o(\Sigma),\\*
 \|J'(W)-J'(V)\|_{\HH'}&\le C_k\nn{W-V}=o(\sqrt\Sigma).
\end{align*}
Combining with the bounds for $J(V)$ and $J'(V)$ proves \eqref{ex:first}.

\smallskip\noindent\emph{Step 2. Spectral gap for one bubble.}
Let $D=\R^n$ for an interior center and $D=\R^3_+$ for a boundary center, and
recall from Lemma~\ref{tree:gram} the modes $z_0=-aU-t\cdot\nabla U$ and
$z_l=-\partial_l U$ for $1\le l\le m$. We show that if $v\in L^p(D)$ with
$\nabla v\in L^2(D)$ satisfies
\begin{align*}
 \int_D U^{p-1}v&=0,\\*
 \int_D U^{p-2}z_l v&=0\quad (0\le l\le m),
\end{align*}
then, with $\gamma=4/(n+4)$,
\begin{equation}\label{ex:sphere}
 (p-1)\int_D U^{p-2}v^2\le(1-\gamma)\int_D|\nabla v|^2.
\end{equation}
On $\R^n$ this follows \cite[Appendix~D]{Rey} and \cite[Lemma~A1]{BE}; we
compute $\gamma=4/(n+4)$ via stereographic projection and include the
half-space case.

For $D=\R^3_+$, even reflection across $\{t_3=0\}$ is orthogonal to the odd
mode $z_3=-\partial_3 U$ and doubles all other pairings and both integrals in
\eqref{ex:sphere}, reducing to $\R^n$.

Consider inverse stereographic projection $t\mapsto\zeta\in\mathbb S^n$ with
$\omega(t)=2/(1+|t|^2)$,
\begin{align*}
 \zeta_0&=\frac{|t|^2-1}{1+|t|^2},\\*
 \zeta_l&=\frac{2t_l}{1+|t|^2}\quad (1\le l\le n),
\end{align*}
and write $v(t)=\omega(t)^a f(\zeta)$. The spherical metric is $\omega^2\Id$
and the volume element is $\omega^n\dd t$. Since $2a+2=n$,
\begin{align*}
 -\Delta\omega^a&=\frac{n(n-2)}{4}\omega^{a+2},\\*
 U^{p-2}&=\frac{n(n-2)}{4}\omega^2,\\*
 z_l&=a\zeta_l U\quad (0\le l\le n).
\end{align*}
For smooth compactly supported $v$, integration by parts yields
\begin{align*}
 \int_{\R^n}|\nabla v|^2
 &=\int_{\R^n}\big(\omega^{2a}|\nabla(f\circ\zeta)|^2
       +\nabla\omega^a\cdot\nabla(\omega^a(f\circ\zeta)^2)\big)\\*
 &=\int_{\mathbb S^n}\left(|\nabla_{\mathbb S^n}f|^2
       +\frac{n(n-2)}{4}f^2\right),\\*
 \int_{\R^n}U^{p-2}v^2&=\frac{n(n-2)}{4}\int_{\mathbb S^n}f^2.
\end{align*}
Cutting off a general $v$ between $B_R$ and $B_{2R}$ with gradient $O(R^{-1})$
gives
\[
 R^{-1}\|v\|_{2,B_{2R}\setminus B_R}
 \le C\|v\|_{p,\R^n\setminus B_R}\longrightarrow 0
\]
as $R\to\infty$; mollification yields smooth compactly supported
approximations converging in $L^p(\R^n)$ and gradient norm, hence in
$H^1(\mathbb S^n)$, passing both identities to the limit.

Because $U$ is a constant multiple of $\omega^a$, the orthogonality conditions
become
\begin{align*}
 \int_{\mathbb S^n}f&=0,\\*
 \int_{\mathbb S^n}f\zeta_l&=0\quad (0\le l\le n),
\end{align*}
removing spherical harmonics of degrees $0$ and $1$. Since degree-$j$
harmonics have eigenvalue $j(j+n-1)$, the lowest remaining eigenvalue is
$2(n+1)$, so
\[
 \int_{\mathbb S^n}|\nabla_{\mathbb S^n}f|^2\ge 2(n+1)\int_{\mathbb S^n}f^2.
\]
With $p-1=(n+2)/(n-2)$, the spherical identities yield \eqref{ex:sphere} via
\[
 \frac{(p-1)n(n-2)/4}{2(n+1)+n(n-2)/4}
 =\frac{n(n+2)/4}{(n^2+6n+8)/4}=\frac{n}{n+4}=1-\gamma.
\]

\smallskip\noindent\emph{Step 3. Coercivity of the second variation at $W$.}
For fixed $k$ and small $d_0>0$, we claim that every $z\in Y$ and $v\in\HH$
with $Q(z)^*v=0$ satisfy
\begin{equation}\label{ex:coercive}
 (p-1)\int W^{p-2}v^2\le(1-\gamma/2)\nn v^2.
\end{equation}
Otherwise, along a sequence $d_0\downarrow 0$ with indices suppressed, there
are $z\in Y$ and $v\in\HH$ with $Q(z)^*v=0$, $\nn v=1$, and
\[
 (p-1)\int W^{p-2}v^2>1-\frac{\gamma}{2}.
\]
Set $\widehat v_i=\delta_i^a v\circ\Psi_i$ in the charts of
Lemma~\ref{tree:gram}. For fixed $R>0$ and small $d_0$,
\[
 \|\nabla\widehat v_i\|_{2,D\cap B_R}+\|\widehat v_i\|_{p,D\cap B_R}\le C,
\]
independent of $R$. Along a diagonal subsequence,
$\widehat v_i\rightharpoonup v_i$ in $H^1(D\cap B_R)$ and
$\widehat v_i\to v_i$ in $L^2(D\cap B_R)$ for all $i,R$, with $v_i\in L^p(D)$.
Since $\Psi_i(D\cap B_R)$ are disjoint for small $d_0$ and the metrics tend to
$\Id$, weak lower semicontinuity and letting $R\to\infty$ give
\begin{align*}
 \sum_{i=1}^k\int_{D\cap B_R}|\nabla v_i|^2
 &\le\liminf\int_\Omega|\nabla v|^2\le 1,\\*
 \sum_{i=1}^k\int_D|\nabla v_i|^2&\le 1.
\end{align*}

For any column source $f_i$ of $(P_i,Z_i)$, Step~3 of Lemma~\ref{tree:gram}
gives $|f_i|\le CU_i^{p-1}$, so
\[
 \left|\int_{\Omega\setminus\Psi_i(D\cap B_R)}f_i v\right|
 \le C\left(\int_{\R^n\setminus B_{R/2}}U^p\right)^{1/q}.
\]
On $D\cap B_R$ the rescaled sources converge uniformly to $U^{p-1}$ or
$(p-1)U^{p-2}z_l$; sending $d_0\downarrow 0$ then $R\to\infty$ shows that each
$v_i$ satisfies the orthogonality conditions of Step~2.

Set $\alpha=p-2$. By Step~1 and Sobolev's inequality, $\|W-V\|_p=o(1)$ and
$\|W\|_p+\|V\|_p\le C_k$. Since $\alpha n/2=p$, \eqref{eq:power} and H\"older
give
\[
 \left|\int(W^\alpha-V^\alpha)v^2\right|
 \le\|W^\alpha-V^\alpha\|_{n/2}\|v\|_p^2
 \le C_k\|W-V\|_p^{\min\{\alpha,1\}}=o(1).
\]
For fixed $R>0$ and small $d_0$, $\Psi_i(D\cap B_R)\subset\Omega_i$, so
uniformly on $D\cap B_R$ for $j\ne i$,
\begin{align*}
 \delta_i^a U_i(\Psi_i(t))&\longrightarrow U(t),\\*
 \delta_i^a U_j(\Psi_i(t))&\le C_k(\delta_i\delta_j)^a\longrightarrow 0.
\end{align*}
Since $a(\alpha+2)=n$, changing variables and local $L^2$ convergence yield
\begin{align*}
 \int_{\Psi_i(D\cap B_R)}V^\alpha v^2
 &=\int_{D\cap B_R}(\delta_i^a V\circ\Psi_i)^\alpha
       \widehat v_i^{\,2}\,\delta_i^{-n}|\det D\Psi_i|\dd t\\*
 &\longrightarrow\int_{D\cap B_R}U^\alpha v_i^2.
\end{align*}
Define
\[
 \Omega_R=\bigcup_{i=1}^k\Psi_i(D\cap B_R).
\]
Since each $\Psi_i(D\cap B_R)$ contains $B_{R\delta_i/2}(y_i)\cap\Omega$ for
small $d_0$, H\"older and Sobolev yield
\[
 \int_{\Omega\setminus\Omega_R}V^\alpha v^2
 \le C\|V\|_{p,\Omega\setminus\Omega_R}^\alpha
 \le C_k\|U\|_{p,\R^n\setminus B_{R/2}}^\alpha\longrightarrow 0
\]
as $R\to\infty$. Sending $d_0\downarrow 0$ then $R\to\infty$ and applying
\eqref{ex:sphere} to each $v_i$ gives
\[
 (p-1)\int W^\alpha v^2
 \longrightarrow(p-1)\sum_{i=1}^k\int_D U^\alpha v_i^2
 \le(1-\gamma)\sum_{i=1}^k\int_D|\nabla v_i|^2\le 1-\gamma.
\]
Although this limit argument runs at fixed $k$, disjointness of
$\Psi_i(D\cap B_R)$ gives the uniform gradient sum bound above, so summing
\eqref{ex:sphere} removes $k$. This contradicts the choice of $v$ and proves
\eqref{ex:coercive}.

\smallskip\noindent\emph{Step 4. Uniform radius and lower bound.}
For $Q(z)^*w=0$, \eqref{ex:coercive} yields $J''(W)[w,w]\ge(\gamma/2)\nn w^2$.
Since $W>0$ implies $|(W+tw)_+-W|\le |w|$ and $(W+tw)_++W\le 2W+|w|$ for
$t\in[0,1]$, \eqref{eq:power} gives
\[
 \big|(J''(W+tw)-J''(W))[w,w]\big|
 \le\begin{cases}
  C\int|w|^p, & 0<\alpha\le 1,\\
  C\int\big(|w|^p+W^{\alpha-1}|w|^3\big), & \alpha>1.
 \end{cases}
\]
When $\alpha>1$, bounding $\|W\|_p$ directly would make $r$ shrink with $k$.
Using $p=\alpha+2$ instead, H\"older's inequality absorbs $W^\alpha$ into
$\int W^\alpha w^2$, controlled uniformly in $k$ by \eqref{ex:coercive}:
\begin{align*}
 \int W^{\alpha-1}|w|^3
 &=\int(W^\alpha w^2)^{(\alpha-1)/\alpha}|w|^{p/\alpha}\\*
 &\le\left(\int W^\alpha w^2\right)^{(\alpha-1)/\alpha}
    \left(\int|w|^p\right)^{1/\alpha}
  \le C\nn w^3.
\end{align*}
Hence, with $C>0$ independent of $k$,
\[
 \big|(J''(W+tw)-J''(W))[w,w]\big|\le C(\nn w^\alpha+\nn w)\nn w^2.
\]
Choosing $r>0$ independent of $k$ so that $C(r^\alpha+r)\le\gamma/4$ gives
$J''(W+tw)[w,w]\ge(\gamma/4)\nn w^2$ for $\nn w\le r$ and $0\le t\le 1$.

On $Y$, $\Sigma>0$. Put $\eps=\|J'(W)\|_{\HH'}/\sqrt\Sigma$, so $\eps=o(1)$ by
\eqref{ex:first}. Taylor's and Young's inequalities give
\begin{align*}
 J(W+w)
 &=J(W)+J'(W)[w]+\int_0^1(1-t)J''(W+tw)[w,w]\dd t\\*
 &\ge kE_0+c_0\Sigma-o(\Sigma)-\eps\sqrt\Sigma\nn w+\frac{\gamma}{8}\nn w^2\\*
 &\ge kE_0+\big(c_0-o(1)-4\eps^2/\gamma\big)\Sigma+\frac{\gamma}{16}\nn w^2.
\end{align*}
Shrinking $d_*(k)>0$ yields \eqref{ex:fiberlower} with
$c=\min\{c_0/2,\gamma/16\}$, independent of $k$.
\end{proof}

\vskip20pt

\section{Energy loss along a Palais--Smale sequence}\label{ex:ps}

At $p=2n/(n-2)$, a Palais--Smale sequence may lose energy in the weak limit
through bubbling. We show that the energy lost is an integer multiple of
$e=S/(2n)$: interior concentration loses $2e$, whereas boundary concentration
reflects evenly across $\partial\Omega$ and loses $e$, following \cite{Str}.

\begin{lemma}\label{ex:gap}
Let $(u_j)\subset\HH$ satisfy $J(u_j)\to c$ and $J'(u_j)\to 0$ in $\HH'$.
Along a subsequence, $u_j\rightharpoonup u$ in $\HH$ for a critical point $u$
with $J'(u)=0$, and there is an integer $m\ge 0$ such that
\[
 c-J(u)=me.
\]
Moreover, every nonzero critical point of $J$ is a positive classical solution
of \eqref{np}.
\end{lemma}

\begin{proof}[Proof of Lemma~\ref{ex:gap}]
\smallskip\noindent\emph{Step 1. The weak limit and the first remainder.}
By \eqref{ex:variation}, for $w\in\HH$ and $w^-=\max\{-w,0\}$,
\begin{align}
 \frac1n\nn w^2&=J(w)-\frac1p J'(w)[w],\label{ps:norm}\\*
 \nn{w^-}^2&=-J'(w)[w^-].\label{ps:negative}
\end{align}
Thus every Palais--Smale sequence $(u_j)$ at level $c$ satisfies
\begin{align*}
 \frac1n\nn{u_j}^2&\le C+o(1)\nn{u_j},\\*
 \nn{u_j^-}&\le\|J'(u_j)\|_{\HH'}\longrightarrow 0,
\end{align*}
so $(u_j)$ is bounded in $\HH$. Passing to a subsequence, $u_j\rightharpoonup u$
in $\HH$ and $u_j\to u$ in $L^2(\Omega)$ and almost everywhere. Since
$(p-1)q=p$ and $q>1$, the $L^q$ bound and pointwise convergence give
$(u_j)_+^{p-1}\rightharpoonup u_+^{p-1}$ in $L^q(\Omega)$, so for all
$\phi\in\HH$,
\[
 J'(u)[\phi]=\ip{u}{\phi}-\int_\Omega u_+^{p-1}\phi
 =\lim_{j\to\infty}J'(u_j)[\phi]=0,
\]
and $\nn{u_j^-}\to 0$ gives $u^-=0$, hence $u\ge 0$.

We use the Brezis--Lieb splitting \cite[Theorem~1]{BL} on $\Omega$ and on the
rescaled domains below: for $\gamma\in\{p-1,p\}$, if $(f_j)$ is bounded in
$L^p$, $f_j\to g$ almost everywhere, and $g_j\to g$ in $L^p$, then
\begin{equation}\label{ex:split}
 (f_j)_+^\gamma-(f_j-g_j)_+^\gamma-(g_j)_+^\gamma\longrightarrow 0
 \quad\text{in }L^{p/\gamma}.
\end{equation}
Here $\gamma\ge p-1>1$ and $p/\gamma\in\{1,q\}\subset[1,\infty)$. Taking
$g_j=g$ first, put
\[
 h_j=(f_j)_+^\gamma-(f_j-g)_+^\gamma-g_+^\gamma.
\]
By the mean value theorem and Young's inequality, for each $\eps>0$,
\[
 |h_j|\le C\big(|f_j-g|^{\gamma-1}|g|+|g|^\gamma\big)
 \le\eps|f_j-g|^\gamma+C_\eps|g|^\gamma.
\]
Since $h_j\to 0$ almost everywhere and $(|h_j|-\eps|f_j-g|^\gamma)_+$ is
dominated by $C_\eps|g|^\gamma\in L^{p/\gamma}$, dominated convergence and the
triangle inequality yield
\begin{align*}
 \limsup_{j\to\infty}\|h_j\|_{p/\gamma}
 &\le\limsup_{j\to\infty}
     \big\|\big(|h_j|-\eps|f_j-g|^\gamma\big)_+\big\|_{p/\gamma}
     +\eps\sup_j\|f_j-g\|_p^\gamma\\*
 &=\eps\sup_j\|f_j-g\|_p^\gamma.
\end{align*}
Letting $\eps\downarrow 0$ gives $\|h_j\|_{p/\gamma}\to 0$. Passing from $g$
to $g_j$ follows from the mean value theorem and H\"older's inequality:
\[
 \|(g_1)_+^\gamma-(g_2)_+^\gamma\|_{p/\gamma}
 \le\gamma(\|g_1\|_p+\|g_2\|_p)^{\gamma-1}\|g_1-g_2\|_p.
\]

Set $z_j=u_j-u$, so $z_j\rightharpoonup 0$ in $\HH$ and
$\nn{u_j}^2=\nn u^2+\nn{z_j}^2+o(1)$. Applying \eqref{ex:split} with $f_j=u_j$
and $g_j=u$ for $\gamma=p,p-1$ and using $L^q(\Omega)\hookrightarrow\HH'$ gives
\begin{equation}\label{ps:first}
 \begin{aligned}
  J(z_j)&=J(u_j)-J(u)+o(1)\longrightarrow c-J(u),\\
  J'(z_j)&=J'(u_j)-J'(u)+o(1)\longrightarrow 0\quad\text{in }\HH'.
 \end{aligned}
\end{equation}

\smallskip\noindent\emph{Step 2. Regularity and positivity.}
We treat jointly a nonnegative critical point $u\in\HH$ on $\Omega$ and a
nonnegative weak solution $u\in H^1_{\mathrm{loc}}(\R^n)\cap L^p(\R^n)$ of
$-\Delta u=u^{p-1}$ on $\R^n$ with $\lambda=0$, as needed for the limit
profiles below.

Following Brezis--Kato \cite[\S2]{BK}, for $\beta\ge 2$ and $\tau>0$ put
$u_\tau=\min\{u,\tau\}$, $f=u\,u_\tau^{(\beta-2)/2}$, and
$\psi=u\,u_\tau^{\beta-2}$. For fixed $\tau$, $f,\psi$ are Lipschitz in $u$
with $u\psi=f^2$, $\psi|\nabla u|\le f|\nabla f|$, and
\[
 \nabla u\cdot\nabla\psi\ge\frac{4(\beta-1)}{\beta^2}|\nabla f|^2.
\]
Take $\eta\equiv 1$ on $\Omega$, and in $\R^n$ a smooth compactly supported
cutoff $0\le\eta\le 1$. Testing with $\eta^2\psi$ and using Young's inequality,
\[
 2\eta\psi|\nabla u|\,|\nabla\eta|
 \le\frac{2(\beta-1)}{\beta^2}\eta^2|\nabla f|^2+C_\beta f^2|\nabla\eta|^2,
\]
Sobolev's and H\"older's inequalities give, for any $\Lambda>0$,
\begin{align*}
 \|\eta f\|_p^2
 &\le C_\beta\int\big(u^{p-2}\eta^2+|\nabla\eta|^2\big)f^2\\*
 &\le C_\beta\int\big(\Lambda\eta^2+|\nabla\eta|^2\big)f^2
      +C_\beta\|u^{p-2}\mathbf{1}_{\{u^{p-2}>\Lambda\}}\|_{n/2,\operatorname{supp}\eta}
          \|\eta f\|_p^2.
\end{align*}
Since $(p-2)n/2=p$ and $u\in L^p$, choose $\Lambda>0$ independent of $\tau$ so
the last coefficient is at most $1/2$. Absorbing it, using $f^2\le u^\beta$,
and letting $\tau\to\infty$ yield
\[
 \|\eta u^{\beta/2}\|_p^2
 \le 2C_\beta\int\big(\Lambda\eta^2+|\nabla\eta|^2\big)u^\beta.
\]
Each step replaces $\beta$ by $\beta p/2=\beta n/(n-2)$, on a smaller ball in
$\R^n$. At $\beta=2$ the right-hand side is finite since $u\in L^2(\Omega)$ or
$u\in L^2_{\mathrm{loc}}(\R^n)$; finitely many steps reach $\beta>n(p-1)$, so
$u^{p-1}\in L^\sigma$ with $\sigma=\beta/(p-1)>n$. By $W^{2,p}$ and
Schauder estimates, $u\in W^{2,\sigma}\subset C^{1,\alpha}$,
hence $u^{p-1}\in C^{0,\alpha}$ as $p-1>1$ and $u\in C^{2,\alpha}$ for some
$\alpha>0$.

If $u\ne 0$, the strong maximum principle \cite[Theorem~3.5]{GT} gives $u>0$ in
the interior. On $\partial\Omega$, $u(x)=0$ would force $\partial_\nu u(x)<0$
by Hopf's lemma \cite[Lemma~3.4]{GT}, contradicting the Neumann condition;
hence $u>0$ on $\overline\Omega$.

\smallskip\noindent\emph{Step 3. A nonzero limit after rescaling.}
Let $(z_j)\subset\HH$ satisfy
\begin{equation}\label{ps:rem}
 \begin{aligned}
  z_j&\rightharpoonup 0\quad\text{in }\HH,\\
  J'(z_j)&\longrightarrow 0\quad\text{in }\HH',\\
  J(z_j)&\longrightarrow\ell.
 \end{aligned}
\end{equation}
By \eqref{ps:norm}, \eqref{ps:negative}, and $J'(z_j)[z_j]=o(1)$, we have
$\nn{z_j^-}\to 0$ and
\begin{align*}
 \nn{z_j}^2&\longrightarrow n\ell,\\*
 \int_\Omega|z_j|^p&=\int_\Omega(z_j)_+^p+o(1)\longrightarrow n\ell.
\end{align*}
Thus $\ell\ge 0$; if $\ell=0$, then $z_j\to 0$ in $\HH$. Assume now $\ell>0$.

To locate concentration, let $\|\phi\|_p^2\le C\nn\phi^2$ on $\HH$ and fix
$0<\eps_0<n\ell$ with $C\eps_0^{2/n}<1/2$. By continuity, for large $j$ there
exist $x_j\in\overline\Omega$ and $r_j>0$ such that
\begin{equation}\label{ps:mass}
 \int_{B_{r_j}(x_j)\cap\Omega}|z_j|^p
 =\max_{x\in\overline\Omega}\int_{B_{r_j}(x)\cap\Omega}|z_j|^p
 =\eps_0.
\end{equation}
Let $0\le\zeta\le 1$ be smooth, supported in $B_{r_j}(x)$ for some
$x\in\overline\Omega$, with $\|\nabla\zeta\|_n\le C$. Since
$\|z_j\nabla\zeta\|_2\le C\|z_j\|_p$, the functions $\zeta^2 z_j$ are bounded
in $\HH$ uniformly in $\zeta$. Expanding $|\nabla(\zeta z_j)|^2$ in
$J'(z_j)[\zeta^2 z_j]=o(1)$ and applying H\"older with $(p-2)/p=2/n$ give
\begin{equation}\label{ex:cut}
 \begin{aligned}
  \nn{\zeta z_j}^2
  &=\ip{z_j}{\zeta^2 z_j}+\int_\Omega z_j^2|\nabla\zeta|^2\\
  &=\int_\Omega\zeta^2(z_j)_+^p+\int_\Omega z_j^2|\nabla\zeta|^2+o(1)\\
  &\le\left(\int_{B_{r_j}(x)\cap\Omega}|z_j|^p\right)^{2/n}
       \|\zeta z_j\|_p^2+\int_\Omega z_j^2|\nabla\zeta|^2+o(1).
 \end{aligned}
\end{equation}
Sobolev's inequality and \eqref{ps:mass} then imply
\begin{equation}\label{ps:absorb}
 \|\zeta z_j\|_p^2\le 2C\int_\Omega z_j^2|\nabla\zeta|^2+o(1).
\end{equation}
If $r_j\ge\rho_0>0$ along a subsequence, cover $\overline\Omega$ by finitely
many balls of radius $\rho_0/2$ centered in $\overline\Omega$ and apply
\eqref{ps:absorb} with cutoffs supported in concentric balls of radius
$\rho_0$. Since $z_j\to 0$ in $L^2(\Omega)$, this yields $\|z_j\|_p\to 0$,
contradicting $\ell>0$. Hence $r_j\to 0$.

Write $d_j=\dist(x_j,\partial\Omega)$. Along a subsequence, two cases arise:
\begin{itemize}
 \item[(i)] if $d_j/r_j\to\infty$, set $D=\R^n$ and $\Psi_j(y)=x_j+r_j y$;
 \item[(ii)] if $d_j/r_j$ is bounded, set $D=\R^n_+$. In coordinates at a
 nearest boundary point with inward $n$-th axis, $\Omega$ is locally
 $x_n>\varphi_j(x')$ with $\varphi_j(0)=0$, $\nabla\varphi_j(0)=0$, and uniform
 $|D^2\varphi_j|\le C$. Set
 \[
  \Psi_j(y)=(r_j y',\,r_j y_n+\varphi_j(r_j y')).
 \]
\end{itemize}
For fixed $R>0$ and large $j$, $\Psi_j(D\cap B_R)\subset\Omega$, and
\begin{align*}
 |\det D\Psi_j|&=r_j^n,\\*
 g_j&=r_j^{-2}(D\Psi_j)^t D\Psi_j=\Id+O(r_j R),
\end{align*}
since $D\Psi_j$ is lower triangular in~(ii). Putting
$v_j=r_j^a z_j\circ\Psi_j$, since $2a+2=pa=n$,
\[
 \int_{D\cap B_R}\big(|\nabla v_j|^2+|v_j|^p\big)
 \le 2\int_\Omega\big(|\nabla z_j|^2+|z_j|^p\big)\le C.
\]
By a diagonal argument, a subsequence satisfies $v_j\rightharpoonup v$ in
$H^1(D\cap B_R)$ and $v_j\to v$ in $L^2(D\cap B_R)$ and almost everywhere for
every $R>0$, with $\nabla v\in L^2(D)$ and $v\in L^p(D)$. Since
\[
 \|v_j^-\|_{p,D\cap B_R}\le\|z_j^-\|_p\longrightarrow 0,
\]
we have $v\ge 0$.

Suppose $v=0$. Take $R=2$ in~(i); in~(ii), in the boundary chart $x_j=(0,d_j)$
with $d_j/r_j$ bounded and $|\nabla\varphi_j|=O(r_j)$, so for some fixed $R>0$
the image $\Psi_j(D\cap B_R)$ contains $B_{2r_j}(x_j)\cap\Omega$ for large $j$,
giving
\[
 r_j^{-2}\int_{B_{2r_j}(x_j)\cap\Omega}z_j^2
 \le\int_{D\cap B_R}v_j^2\longrightarrow 0.
\]
Take a maximal $r_j/2$-separated set in $B_{r_j}(x_j)\cap\Omega$; the disjoint
$r_j/4$-balls around its points lie in $B_{5r_j/4}(x_j)$, so at most $5^n$
balls of radius $r_j/2$ cover $B_{r_j}(x_j)\cap\Omega$. On each ball choose a
cutoff $\zeta=1$ supported in the concentric $r_j$-ball with
$|\nabla\zeta|\le C/r_j$; then $\|\nabla\zeta\|_n\le C$ and \eqref{ps:absorb}
gives
\[
 \|\zeta z_j\|_p^2
 \le Cr_j^{-2}\int_{B_{2r_j}(x_j)\cap\Omega}z_j^2+o(1)\longrightarrow 0.
\]
Summing over the cover contradicts \eqref{ps:mass}, so $v\ne 0$.

For $\phi\in C_c^\infty(\overline D)$, $r_j^{-a}\phi\circ\Psi_j^{-1}$,
extended by zero outside the chart, is bounded in $\HH$; testing $J'(z_j)$
yields
\[
 \int_D\big(g_j^{-1}\nabla v_j\cdot\nabla\phi
       +\lambda r_j^2 v_j\phi-(v_j)_+^{p-1}\phi\big)=o(1).
\]
On $\operatorname{supp}\phi$, $g_j^{-1}\to\Id$ uniformly and
$(v_j)_+^{p-1}\rightharpoonup v^{p-1}$ in $L^q$, so for every
$\phi\in C_c^\infty(\overline D)$,
\begin{equation}\label{ps:limit}
 \int_D\nabla v\cdot\nabla\phi=\int_D v^{p-1}\phi.
\end{equation}
If $D=\R^n_+$, taking $\phi(y)=\psi(y',y_n)+\psi(y',-y_n)$ with
$\psi\in C_c^\infty(\R^n)$ shows that the even extension of $v$ satisfies
$-\Delta v=v^{p-1}$ weakly on $\R^n$. By Step~2, the whole-space solution is
positive and $C^2$, hence a bubble $U_{\delta,x}$ by
\cite[Corollary~8.2(b)]{CGS}. When $D=\R^n_+$, even reflection across
$\{y_n=0\}$ forces its center onto $\{y_n=0\}$ and halves its integral, giving
\begin{equation}\label{ps:profile}
 S_D=\int_D|\nabla v|^2=\int_D v^p
 =\begin{cases}
  S, & D=\R^n,\\
  S/2, & D=\R^n_+.
 \end{cases}
\end{equation}

\smallskip\noindent\emph{Step 4. Subtracting one profile and conclusion.}
To retain nearly all bubble energy while keeping the chart flat, set
\[
 R_j=\begin{cases}
  \min\{r_j^{-1/2},\,d_j/(8r_j)\}, & D=\R^n,\\
  r_j^{-1/2}, & D=\R^n_+,
 \end{cases}
\]
so $R_j\to\infty$ and $r_j R_j\to 0$. In~(i) $4r_j R_j\le d_j/2$, while
in~(ii) the chart has fixed radius; in either case $\Psi_j$ is defined on
$D\cap B_{4R_j}$ with $|g_j^{-1}-\Id|\le C r_j R_j$.

Choose $\zeta\in C_c^\infty(B_2)$ with $0\le\zeta\le 1$ and $\zeta=1$ on
$B_1$. Put $\zeta_R(y)=\zeta(y/R)$, $\widetilde v_j=\zeta_{R_j}v$, and
$V_j(\Psi_j(y))=r_j^{-a}\widetilde v_j(y)$, extended by zero outside the chart.
Since $\|\nabla\zeta_R\|_n=\|\nabla\zeta\|_n$,
\[
 \|\nabla(\widetilde v_j-v)\|_2+\|\widetilde v_j-v\|_p
 \le\|\nabla v\|_{2,D\setminus B_{R_j}}
   +C\|v\|_{p,D\setminus B_{R_j}}\longrightarrow 0.
\]
By \eqref{ps:profile}, $x=\Psi_j(y)$, and H\"older's inequality,
\begin{align*}
 \int_\Omega|\nabla V_j|^2
 &=\int_{D\cap B_{2R_j}}g_j^{-1}\nabla\widetilde v_j\cdot\nabla\widetilde v_j
   \longrightarrow S_D,\\*
 \int_\Omega V_j^p&=\int_D\widetilde v_j^{\,p}\longrightarrow S_D,\\*
 \|V_j\|_2&\le|\operatorname{supp}V_j|^{1/n}\|V_j\|_p\le C r_j R_j\longrightarrow 0,
\end{align*}
so $V_j\rightharpoonup 0$ in $\HH$ and $J(V_j)\to S_D/n$.

For $\nn\phi\le 1$, set $\phi_j=r_j^a\zeta_{2R_j}\phi\circ\Psi_j$, extended by
zero in $D$; scaling and H\"older give
\[
 \|\nabla\phi_j\|_2+\|\phi_j\|_p
 \le C\big(\|\nabla\phi\|_2+(1+\|\nabla\zeta_{2R_j}\|_n)\|\phi\|_p\big)\le C.
\]
Since $\zeta_{2R_j}=1$ on $\operatorname{supp}\widetilde v_j$, the metric
bound and Cauchy--Schwarz on the $\lambda$-term yield
\[
 J'(V_j)[\phi]=\int_D\big(\nabla\widetilde v_j\cdot\nabla\phi_j
       -\widetilde v_j^{\,p-1}\phi_j\big)+O(r_j R_j+\|V_j\|_2).
\]
Testing \eqref{ps:limit} with $\phi_j\in H^1(D)$ by density, subtracting, and
taking $\sup_{\nn\phi\le 1}$ give
\[
 \|J'(V_j)\|_{\HH'}
 \le C\big(\|\nabla(\widetilde v_j-v)\|_2+\|\widetilde v_j^{\,p-1}-v^{p-1}\|_q
       +r_j R_j+\|V_j\|_2\big)\longrightarrow 0.
\]

Extend $v_j$ by zero from $D\cap B_{4R_j}$ to $D$. Then $v_j\to v$ almost
everywhere, $\|v_j\|_{p,D}\le\|z_j\|_p$, and $\widetilde v_j\to v$ in
$L^p(D)$. For $\gamma\in\{p-1,p\}$, since the difference vanishes off
$\operatorname{supp}V_j$ and $r_j^n(r_j^{-a\gamma})^{p/\gamma}=1$,
\eqref{ex:split} on $D$ with $f_j=v_j$ and $g_j=\widetilde v_j$ gives
\[
 \|(z_j)_+^\gamma-(z_j-V_j)_+^\gamma-(V_j)_+^\gamma\|_{p/\gamma}
 \longrightarrow 0.
\]
For $\gamma=p-1$, \eqref{ex:variation} yields
\[
 J'(z_j-V_j)=J'(z_j)-J'(V_j)+o(1)\longrightarrow 0\quad\text{in }\HH'.
\]
Using \eqref{Funct}, \eqref{ex:variation}, and the $\gamma=p$ splitting in the
identity
\[
 J(w)-\frac12 J'(w)[w]=\frac1n\int_\Omega(w_+)^p,
\]
since $J'(z_j),J'(z_j-V_j)\to 0$, we obtain
\[
 J(z_j-V_j)=J(z_j)-\frac1n\int_\Omega V_j^p+o(1)
 \longrightarrow\ell-\frac{S_D}{n}.
\]
Thus $z_j-V_j$ satisfies \eqref{ps:rem} at the lower level
\begin{equation}\label{ps:next}
 0\le\ell-\frac{S_D}{n}
 =\begin{cases}
  \ell-2e, & D=\R^n,\\
  \ell-e, & D=\R^n_+,
 \end{cases}
\end{equation}
where $\ell-S_D/n\ge 0$ by \eqref{ps:norm}, and \eqref{ps:negative} gives
\[
 \nn{(z_j-V_j)^-}\le\|J'(z_j-V_j)\|_{\HH'}\longrightarrow 0,
\]
so every subsequent limit remains nonnegative.

By \eqref{ps:first}, the first remainder has level $\ell=c-J(u)$. While
$\ell>0$, \eqref{ps:next} reduces $\ell$ by at least $e$ while keeping
$\ell\ge 0$, so finitely many steps drive $\ell$ and, by \eqref{ps:norm}, the
remainder in $\HH$ to $0$. Subtracting $N_1$ half-space and $N_2$ whole-space
profiles yields
\[
 c-J(u)=N_1\frac{S}{2n}+N_2\frac{S}{n}=(N_1+2N_2)e,
\]
completing the proof together with Step~2.
\end{proof}

\vskip20pt

\section{The descent flow and the proof of Theorem~\ref{main}}\label{ex:conclusion}

We now combine the intersection result, the energy bounds, and the energy-loss
lemma to prove Theorem~\ref{main} via the descent flow \eqref{intro:flow}.

\begin{proof}[Proof of Theorem~\ref{main}]
\smallskip\noindent\emph{Step 1. Choice of the initial family and the fibers.}
Take $c,r>0$ from Proposition~\ref{ex:target} and $C>0$ from
Proposition~\ref{ex:initial-max}, independent of $k$. Fix $k=2^j$ large enough
that Proposition~\ref{ex:initial-max} applies and
\[
 \eta_k=CkL(s_+)<\min\{cr^2/2,e\}.
\]
Choose $d_1>0$ so that $(2d_1)^{1/\mu}\le e^{-1}$, Lemmas~\ref{tree:gram}
and~\ref{tree:match} and Proposition~\ref{ex:target} hold on $[d_1,2d_1]$, and
for every $d_0\in[d_1,2d_1]$, $s=(d_0/k)^{1/\mu}$ satisfies
\begin{align*}
 s&<s_+,\\*
 |x_i^0-x_{i'}^0|&>Rs\quad (1\le i<i'\le k),\\*
 \dist(x_i^0,\partial\Omega)&>Rs\quad (1\le i\le k,\ n\ge 4).
\end{align*}
This is possible since the $x_i^0$ are distinct and, for $n\ge 4$, lie in
$\Omega$. Then $L(t)\ge t^\mu$ on $(0,(2d_1)^{1/\mu}]$, so for
$d_0\in[d_1,2d_1]$ and $z=(y,\delta)\in Y$,
\[
 \sum_{i=1}^k L(\delta_i)\ge\sum_{i=1}^k\delta_i^\mu=d_0\ge d_1.
\]
For $Q(z)^*w=0$, Proposition~\ref{ex:target} gives
\begin{equation}\label{ex:floors}
 J(W(z)+w)\ge
 \begin{cases}
  kE_0+cd_1, & \nn w<r,\\
  kE_0+cr^2, & \nn w=r.
 \end{cases}
\end{equation}
Next choose $s_->0$ with
\begin{align*}
 s_-&<(d_1/k)^{1/\mu},\\*
 CkL(s_-)&<cd_1/2,
\end{align*}
fixing $A$ in \eqref{ex:open} and $\mathcal A_k=\Phi(\overline A)$. For
$d_0\in[d_1,2d_1]$, setting $y=x^0$, $\delta_i=(d_0/k)^{1/\mu}$, and $w=0$
shows $(x^0,d_0,0)\in A$ and $\Phi(x^0,d_0,0)\in\mathcal F_{d_0}$, so
$A,\mathcal F_{d_0}\ne\varnothing$. As in \cite[(3.2)--(3.3)]{WZ}, set
\[
 S_k^*=\sup_{d_0\in[d_1,2d_1]}\inf_{v\in\mathcal F_{d_0}}J(v).
\]
Then $S_k^*\le M(0)$, and \eqref{ex:section} and \eqref{ex:floors} yield
\begin{equation}\label{ex:bounds}
 \begin{aligned}
  \max_{\xi\in\partial A}J(\Phi(\xi))
  &<kE_0+\frac{cd_1}{2}<kE_0+cd_1\le S_k^*,\\
  S_k^*&\le M(0)=\max_{v\in\mathcal A_k}J(v)
       \le kE_0+\eta_k<kE_0+cr^2.
 \end{aligned}
\end{equation}

\par\medskip\noindent\emph{Step 2. The descent flow and the minimax level.}
In \eqref{intro:flow}, let $\chi\colon\R\to[0,1]$ vanish on
$(-\infty,\,kE_0+3cd_1/4]$, equal $1$ on $[kE_0+cd_1,\infty)$, and be linear
in between. By \eqref{ex:variation}, $\nabla J$ is locally Lipschitz, so the
vector field in \eqref{intro:flow} is locally Lipschitz with norm at most $1$.
Solutions are unique, depend continuously on initial data, and satisfy, for
$0\le t_1\le t_2$,
\[
 \nn{u(t_2)-u(t_1)}\le\int_{t_1}^{t_2}\nn{\dot u(\tau)}\,\dd\tau\le t_2-t_1.
\]
Any finite-time trajectory has a limit and extends, so $\varphi_t$ is global
on $[0,\infty)$ and
\begin{equation}\label{ex:drop}
 \frac{\dd}{\dd t}J(u(t))=\ip{\nabla J(u(t))}{\dot u(t)}
 =-\chi(J(u(t)))\frac{\nn{\nabla J(u(t))}^2}{1+\nn{\nabla J(u(t))}}\le 0.
\end{equation}

Fix $T>0$ and $d_0\in[d_1,2d_1]$, and put $h_t(\xi)=\varphi_{tT}(\Phi(\xi))$
for $t\in[0,1]$ and $\xi\in\overline A$. Lemmas~\ref{tree:gram}
and~\ref{tree:match} verify hypotheses~(i) and~(ii) of
Proposition~\ref{tree:degree}, and \eqref{ex:bounds} gives
$\chi(J(\Phi(\xi)))=0$, hence $h_t(\xi)=\Phi(\xi)$, on $\partial A$. If
$h_t(\xi)=W(z)+w$ with $Q(z)^*w=0$ and $\nn w=r$, then \eqref{ex:floors},
\eqref{ex:drop}, and \eqref{ex:bounds} yield
\[
 kE_0+cr^2\le J(h_t(\xi))\le J(\Phi(\xi))\le M(0)<kE_0+cr^2,
\]
a contradiction. Thus \eqref{tree:wall} holds, so Proposition~\ref{tree:degree}
gives a point in $\varphi_T(\Phi(A))\cap\mathcal F_{d_0}$ and
\[
 M(T)\ge\inf_{v\in\mathcal F_{d_0}}J(v).
\]
Taking the supremum over $d_0\in[d_1,2d_1]$ yields, for $T\ge 0$,
\begin{equation}\label{ex:flow}
 M(T)\ge S_k^*.
\end{equation}
Since $M$ is nonincreasing by \eqref{ex:drop},
\begin{equation}\label{flow:window}
 kE_0+cd_1\le S_k^*\le c_k=\lim_{T\to\infty}M(T)=\inf_{T\ge 0}M(T)
 \le kE_0+\eta_k,
\end{equation}
which proves \eqref{wz}.

\par\medskip\noindent\emph{Step 3. A single trajectory and the weak limit.}
Following \cite[\S5, Step~4]{WZ}, for $\ell\ge 1$ set
\[
 C_\ell=\{v\in\mathcal A_k:J(\varphi_\ell(v))\ge c_k\}.
\]
Each $C_\ell$ is closed and nonempty as $M(\ell)\ge c_k$, and
$C_{\ell+1}\subset C_\ell$ by \eqref{ex:drop}; compactness gives
\[
 v_k\in\bigcap_{\ell\ge 1}C_\ell.
\]
Put $u(t)=\varphi_t(v_k)$. For $t\ge 0$ and any integer $\ell\ge\max\{1,t\}$,
\begin{align*}
 c_k&\le J(u(\ell))\le J(u(t))\le M(t),\\*
 \lim_{t\to\infty}J(u(t))&=c_k.
\end{align*}
For all $v\in\mathcal A_k$ and $t\ge 0$,
\[
 \inf_{\tau\ge 0}J(\varphi_\tau(v))\le J(\varphi_t(v))\le M(t).
\]
Taking the infimum over $t$ gives the upper bound $c_k$, attained at $v_k$,
proving \eqref{intro:identity}.

By \eqref{flow:window}, $J(u(t))\ge kE_0+cd_1$, so $\chi(J(u(t)))=1$.
Integrating \eqref{ex:drop} over $[\ell,\ell+1]$ gives
$t_\ell\in[\ell,\ell+1]$ with
\[
 \frac{\nn{\nabla J(u(t_\ell))}^2}{1+\nn{\nabla J(u(t_\ell))}}
 =J(u(\ell))-J(u(\ell+1))\longrightarrow 0.
\]
Thus $J(u(t_\ell))\to c_k$ and $J'(u(t_\ell))\to 0$ in $\HH'$.

Lemma~\ref{ex:gap} yields a subsequence and an integer $m_k\ge 0$ with
$u(t_\ell)\rightharpoonup u_k$ in $\HH$, $J'(u_k)=0$, and $J(u_k)=c_k-m_k e$.
By \eqref{ps:norm} and \eqref{flow:window},
\begin{align*}
 0\le\frac1n\nn{u_k}^2=J(u_k)
 &=\left(\frac{kE_0}{e}-m_k\right)e+(c_k-kE_0),\\*
 0<cd_1&\le c_k-kE_0\le\eta_k<e.
\end{align*}
Since $kE_0/e\in\{k,2k\}$ is an integer and $0<c_k-kE_0<e$, having
$kE_0/e-m_k\le -1$ would force $J(u_k)<0$, contradicting $J(u_k)\ge 0$. Hence
$kE_0/e-m_k\ge 0$ is an integer and $J(u_k)\ge c_k-kE_0>0$. By Lemma~\ref{ex:gap}, $u_k$ is a positive classical solution of \eqref{np},
proving \eqref{ex:residue} as $k=2^j\to\infty$:
\[
 0<J(u_k)-e\left\lfloor\frac{J(u_k)}{e}\right\rfloor
 =c_k-kE_0\le\eta_k\longrightarrow 0.
\]

Passing to a subsequence of $k=2^j\to\infty$ where each remainder in
\eqref{ex:residue} is less than half the preceding one yields infinitely many
positive solutions with distinct energies. Omitting the unique positive
constant solution $\lambda^{1/(p-2)}$ if necessary leaves infinitely many
nonconstant positive classical solutions.
\end{proof}
 
 \vskip10pt

\noindent\underline{Role of AI in completing this paper:}\  
This paper was completed with the assistance of AI under the authors' guidance. 
The authors instructed the AI to follow the framework set out in \S 1.1, 
and the AI overcame two difficulties described in \S 1.2.

\end{document}